\documentclass[final,reqno]{amsart}
\usepackage{booktabs}
\usepackage{caption}
\usepackage[backend=biber,style=numeric-comp,sorting=nyt,useprefix=true,
  giveninits=true,maxbibnames=99,maxitems=99,isbn=false,eprint=false]{biblatex}
\DeclareSourcemap{\maps[datatype=bibtex]{%
    \map{\step[fieldsource=note,fieldtarget=addendum]}}}
\AtEveryBibitem{\ifentrytype{article}{\clearfield{number}}{}}

\renewcommand*{\intitlepunct}{\addspace}

\DeclareNumChars{ABCSe:}
\DeclareNameWrapperFormat{author}{\textsc{#1}}
\DeclareFieldFormat*{title}{\mkbibemph{#1}}
\DeclareFieldFormat[article,incollection,misc,report]{titlecase}{%
  \ifcurrentfield{title}{\MakeSentenceCase*{#1}}{#1}}
\DeclareFieldFormat{journaltitle}{#1\addcomma}
\DeclareFieldFormat{booktitle}{#1}
\DeclareFieldFormat{edition}{\MakeLowercase{#1}~\bibstring{edition}}
\DeclareFieldFormat{doi}{\url{https://doi.org/#1}}
\renewbibmacro{in:}{\ifentrytype{article}{}{\printtext{\bibstring{in}\intitlepunct}}}
\renewbibmacro{addendum+pubstate}{\setunit{\addperiod\space}\printfield{addendum}}
\usepackage{james}
\usepackage{fullpage}

\graphicspath{{figures/}}

\newlength\mylen

\let\oldnl\nl
\newcommand{\nonl}{\renewcommand{\nl}{\let\nl\oldnl}}

\hypersetup{colorlinks, linkcolor=blue, citecolor=blue, urlcolor=blue}

\numberwithin{equation}{section}

\author{James Jackaman}
\dedicatory{\upshape Department of Mathematical Sciences, NTNU, 7491 Trondheim, Norway \\
  \texttt{james.jackaman@ntnu.no}}

\thanks{This work was supported by the European Union’s Horizon Europe
  research and innovation programme under the Marie Sk{\l}odowska-Curie
  grant agreement No 101108679}

\title{Hamiltonian space-time finite element discretisations\\ of the
  Kadomtsev-Petviashvili equation}
\date{\today}

\begin{document}

\maketitle

\begin{abstract}

  We propose, to the best of our knowledge, the first finite element
  discretisation of the Kadomtsev-Petviashvili equation to exactly
  conserve a consistent discrete Hamiltonian functional. Our
  space-time tensor product scheme is of arbitrarily high order over
  doubly periodic spatial domains. We prove existence and local
  uniqueness of solutions for small time steps, subject to the number
  of degrees of freedom in the first spatial dimension being odd. We
  go on to summarise extensive numerical experiments showing that our
  scheme converges in time and space, and captures the transverse
  instability of line solitons with the correct growth rate.

\end{abstract}


\section{Introduction} \label{sec:introduction}

The Korteweg-de Vries \emph{(KdV)} equation has long been a favourite
prototypical equation for numerical study. This is, in part, due to
both the simplicity of the problem and surprising difficulty in
accurately simulating the dynamics over long time. Indeed,
numerical study of this equation dates back to 1965
\cite{Zabusky1965}, and is one of the simpler nonlinear models
supporting dispersive waves. This dispersion is useful for both
meteorological and oceanographical applications \cite{Rottman2001,
  Helfrich2006}. The main dynamics one can
simulate with the KdV equation are solitary waves (solitons), which
have nonlinear interactions. For modelling physical systems, KdV
suffers from its simplicity: it only supports spatial waves in
one-dimensional space and assumes the solitary wave crests are constant in
the second spatial dimension. While a useful model, in practice waves
have finite crests and typically curve into the second dimension. The
Kadomtsev-Petviashvili \emph{(KP)} equation \cite{Kadomtsev1970, Klein2015}
aims to generalise to waves of this type, including solitary waves with
finite crests \cite{Ablowitz1979, Ehrnstrom2026}, by allowing slow variation
along wave crests through introducing a nonlocal transverse
perturbation. The nonlocality of the transverse perturbation increases
the complexity of our problem significantly, and the accurate
discretisation of this term is the main novelty in this manuscript. If
we assume the solution is constant in this second spatial dimension, KP reduces to exactly the KdV equation, and
the same can be said of the discretisation we shall propose in this
manuscript.

As for KdV, KP is a Hamiltonian PDE
\cite{Molinet2007a}. Hamiltonian PDEs arise from a plethora
of applications, including water waves and geophysical fluids
\cite{Benjamin1982, Shepherd1990}. When discretising Hamiltonian PDEs,
conservation of the Hamiltonian (or related conserved quantities) is
often paramount, as it often leads to stability and/or long-time
qualitative accuracy. Hamiltonian PDEs have long been spatially
discretised with finite differences, which leads to a system of
Hamiltonian ODEs, see for example \cite{Celledoni2012,
  McLachlan1994}. This system may then be discretised by a ``geometric
integrator'' \cite{Hairer2006}. For exact conservation of nonlinear
Hamiltonian PDEs, one would typically choose a discrete gradient
method \cite{Itoh1988, McLachlan1999, Furihata2011}. For linear
problems, or to preserve a modified energy over exponentially long
time, one may also use symplectic integrators \cite{Hairer2006}. We
shall take a different discretisation approach, which in the lowest
order case gives a finite difference scheme in space and a discrete
gradient method in time.

Spatially, our discretisation builds upon KdV finite element
discretisations, which can be designed to conserve either the momentum
(the square of the spatial $L^2$ norm)
\cite{Bona2013} or the Hamiltonian energy
\cite{Winther1980, Matsuo2008, Eidnes2018, self:defocus}. Energy
conserving finite element discretisations of KdV \emph{build the
  variational derivative of the Hamiltonian into the finite element
  space}, which facilitates the mimicking of the continuous arguments
in discrete spaces, which is crucial for non-quadratic Hamiltonians.

Temporally, we shall directly employ the continuous Petrov-Galerkin
\emph{(cPG)} method \cite{French1990, Betsch2000a}, a conforming
finite element discretisation for first order systems in time. This
family of methods is energy conserving for Hamiltonian ODEs
\cite{Hansbo2001}, and the lowest order member of the family is
equivalent to the average vector field method
\cite{Quispel2008} as the test functions are piece-wise
constant. Recently, finite element methods in time have become
increasingly popular \cite[e.g.][]{self:multisym, Akrivis2025,
  Giesselmann2025, Singh2026}, partly due to recent improvements in
their implementation through software packages such as Irksome
\cite{Andrews2026b}. A space-time approach gives a unified
framework for analysis, in addition to allowing for more flexible
adaptive discretisations. Here, we shall consider uniform
discretisations over tensor product space-time meshes, and leave
adaptivity and more flexible meshing as future work.

As we have alluded to, the main difficulty in discretising KP
is that the Hamiltonian is \emph{nonlocal}. In particular, it
involves the action of the antiderivative. The antiderivative can be
approximated through the introduction of an auxiliary variable
\cite[e.g.][]{Cai2022, Dwivedi2026a}. For it to exist, one must
constrain the average value of the solution. This constraint is required for the Hamiltonian
formulation of KP, but not the standard formulation of the problem over the whole plane
\cite{Molinet2007a}. The uniqueness of the auxiliary variable leads to
the main difficulty in both finite difference and finite element
discretisations of KP, as the kernel of the discrete spatial
derivative operator must contain only the constants.  The action of
the antiderivative also appears when discretising vectorial KdV-type
equations, and conservation requires a Lagrange multiplier to enforce
a necessary orthogonality condition between the auxiliary variables
\cite{self:vmkdv}.

A popular approach for discretising KP is spectral
methods \cite[e.g.][]{Klein2011}. This popularity is, in no small part,
due to the antiderivative being a discrete Fourier multiplier. This
allows for the appropriate Fourier mode to be removed through setting
it to zero (under assumptions on the initial data)
\cite{Buvoli2024}. To the best of our knowledge, there are no
spectral methods which have been shown to preserve energy or momentum,
although conservative time stepping has been studied
\cite{Einkemmer2015}. This lack of conservation, and stiffness of the
nonlocal term, lead to severe time step restrictions in practice when
paired with explicit temporal discretisations \cite{Klein2011}. Finite
difference approaches have proven more useful with respect to
conservative discretisations. Mass preserving compact finite
difference methods \cite{Chehab2016} and momentum conserving methods
\cite{FrascaCaccia2022} have been
developed. Additionally, a linearly implicit second order scheme which
preserves a modified (Kahan-type) discrete energy has been recently
proposed \cite{Cai2022}.

While less popular, finite element methods have also been used for the
discretisation of KP, with the first being local
discontinuous Galerkin methods \cite{Xu2005}. While not conservative,
this approach does dissipate momentum (which for KP is equivalent to
stability in the $L^2$ norm over time). This dissipation of momentum
is crucial for proving global existence and uniqueness of
solutions. To the best of our knowledge, exactly momentum conserving
finite element schemes for KP have not yet been designed, although
they can likely be designed through generalisation of exactly momentum
conserving KdV discretisations \cite{Bona2013}.

For the KP equation, energy conservation is more difficult than
momentum. The KP energy contains
within it the nonlocal terms \cite{Molinet2007a}, so any notion of
stability arising from conservation of the energy explicitly depends
on the antiderivative. Additionally, as the energy is unsigned,
conservation does not lead to control of the solution in any norm. We note that through modifying the order of the
nonlinearity and flipping the sign of the nonlinearity, as done for
KdV in \cite{self:defocus}, we may consider a defocusing KP-type
equation where conservation does induce stability in a norm. We leave
the analysis of such a scheme as future work, but note that its
implementation is a simple modification of the proposed method.

In this work, we propose, to the best of our knowledge, the first energy conserving (space-time)
finite element scheme for KP, with the primary novelty
being our spatial discretisation. Our discretisation is formed of a
tensor product of three one-dimensional finite element
discretisations, and we can use arbitrarily high order finite elements
in time and both spatial dimensions independently. While the proposed
method is not provably stable over long time (as the energy does not
induce a norm), we show the stability of its linearisation about zero for \kpone, and
conditional stability for \kptwo. 

The remainder of this paper is structured as follows. In
\S\ref{sec:continuous} we introduce KP, its Hamiltonian
formulation and the system of equations we shall ultimately discretise. In
\S\ref{sec:temporal} we introduce the cPG method as a temporal
discretisation of KP and prove that it conserves the Hamiltonian. In
\S\ref{sec:spatial} we go on to propose an energy conserving spatial
discretisation, which involves introducing an antiderivative operator
which is not always uniquely defined. We show under what conditions
this operator, and therefore our scheme, is uniquely defined, and go
on to show that under these conditions our spatial discretisation is
also energy preserving. In \S\ref{sec:full} we present the fully
discrete scheme, and a linear stability analysis. In
\S\ref{sec:numerics} we summarise extensive numerical experiments, and we
conclude in \S\ref{sec:conclusion}.

\section{Continuous setting} \label{sec:continuous}

In this section we introduce \kp and its Hamiltonian
structure, in addition to remarking upon its properties and
solutions. 

Let $\Omega = \Ox \times \Oy$ be a doubly periodic spatial domain
(i.e., a torus), with $\Ox$ and $\Oy$ copies of $S^1$ rescaled to
lengths $L_x$ and $L_y$. Further, we define a temporal domain $[0,T]$
for $T>0$. On $[0,T] \times \Omega$, the \kp equation for $u(t, x, y)$ is
described by
\begin{equation} \label{eqn:kp}
  \bc{
    u_t + 6uu_x + u_{xxx}
  }_x
  + 3\sigma^2 u_{yy} = 0
  ,
\end{equation}
where $\sigma^2=\pm 1$. We note that the case $\sigma^2 = 1$ is known
as the \kptwo equation and $\sigma^2 = -1$ as the \kpone equation, and
that when $u$ is independent of $y$, \eqref{eqn:kp} reduces to the
$x$-derivative of the KdV equation. In the literature, the
$x$-direction is referred to as the longitudinal direction and $y$ the
transverse direction. Throughout, we write $\sinner{\cdot,\cdot}$ for
the $\leb{2}(\Omega)$ inner product and $\norm{}{\cdot}$ for the
corresponding norm.

Integrating \eqref{eqn:kp} over $\Ox$ we see that
$\partial_y^2 \int_{\Ox} u \di{x} = 0$ as $\Ox$ is periodic. Further,
as this function is periodic over $\Oy$, through integration in $y$ we
observe that any smooth solution must satisfy the compatibility
condition
\begin{equation} \label{eqn:mean}
  \partial_y \int_{\Ox} u \di{x} = 0
  .
\end{equation}
Throughout, we shall only consider initial data $u_0$ satisfying
\eqref{eqn:mean}. For functions $f$ such that $\int_{\Ox} f \di{x} = 0$ for
each $y$ (which, by \eqref{eqn:mean}, include $u_y$), we define the
antiderivative $\pin f$ as the unique function such that $\partial_x \pin f
= f$ and $\int_{\Ox} \pin f \di{x} = 0$ for each $y$. With this in mind, we
define the auxiliary variable $w:= \pin u_y$, which we typically
write as
\begin{equation} \label{eqn:w}
  w_x = u_y, \quad \textrm{subject to} \quad \int_{\Ox} w \di{x} = 0
  .
\end{equation}
Through this auxiliary variable, and assuming $\partial_t \int_{\Ox} u \di{x} = 0$,
we may rewrite the \kp equation as
\begin{equation} \label{eqn:kp-w}
  u_t + 6 u u_x + u_{xxx} + 3 \sigma^2 w_y = 0
  .
\end{equation}

\begin{proposition}[Conservative properties of solutions] \label{pro:cons}

  Let $u$ be a smooth solution of \eqref{eqn:kp-w} over $\Omega$
  satisfying \eqref{eqn:mean}. Then the \emph{mass}, \emph{momentum}
  and \emph{energy} functionals
  \begin{equation} \label{eqn:invariants}
    \mathcal{F}_1(u) := \sinner{u, 1},
    \qquad
    \mathcal{F}_2(u) := \frac12 \sinner{u, u},
    \qquad
    \mathcal{F}_3(u) := \frac12 \sinner{u_x, u_x}
    - \frac32 \sigma^2 \sinner{w, w}
    - \sinner{u^3, 1}
    ,
  \end{equation}
  with $w = \pin u_y$, satisfy
  \begin{equation}
    \ddt{} \mathcal{F}_1(u) = \ddt{} \mathcal{F}_2(u) = \ddt{} \mathcal{F}_3(u) = 0
    .
  \end{equation}

\end{proposition}

To prove this, and to arrive at the form we shall discretise, we (in
line with \cite{Matsuo2008, self:defocus}) consider the Hamiltonian
structure of \kp \cite{Klein2015}. This can be written as
\begin{equation} \label{eqn:ham}
  u_t = \poisson \frac{\delta \mathcal{F}_3(u)}{\delta u},
  \qquad
  \poisson := \partial_x
  ,
\end{equation}
where the Poisson operator $\poisson$ is skew-symmetric in the spatial
$\leb{2}$ inner product, and
$\frac{\delta}{\delta u}$ denotes the first variation with
respect to $u$. As $\pin$ and $\partial_y$ commute and are both
skew-symmetric, $\pin \partial_y$ is
symmetric, and the first variation of $\mathcal{F}_3$ is
\begin{equation} \label{eqn:vder}
  \frac{\delta \mathcal{F}_3(u)}{\delta u}
  = - u_{xx} - 3 u^2 - 3 \sigma^2 \pin w_y
  ,
\end{equation}
with the variations restricted to functions satisfying \eqref{eqn:mean}. We
note that \eqref{eqn:vder} is then only determined up to a function
$\beta(y)$ such that $\int_{\Oy} \beta \di{y} = 0$, and that $\poisson \beta
= \partial_x \beta = 0$.

\begin{proof}[Proof of Proposition~\ref{pro:cons}]

  Mass and momentum follow directly from integrating \eqref{eqn:kp-w}
  against $1$ and $u$ respectively, using periodicity and that
  $\sinner{w_y, u} = - \sinner{w, u_y} = - \sinner{w, w_x} = 0$. For the
  energy, $u_t$ satisfies \eqref{eqn:mean}, so by \eqref{eqn:ham} and
  the skew-symmetry of $\poisson$
  \begin{equation}
    \ddt{} \mathcal{F}_3(u)
    =
    \sinner{\frac{\delta \mathcal{F}_3(u)}{\delta u}, u_t}
    =
    \sinner{\frac{\delta \mathcal{F}_3(u)}{\delta u},
      \poisson \frac{\delta \mathcal{F}_3(u)}{\delta u}}
    =
    0
    ,
  \end{equation}
  concluding the proof.

\end{proof}

The main idea behind the discretisation we propose is to correctly
represent the Hamiltonian structure in the finite element space
while preserving the skew-symmetry of the operators involved. As in
\cite{Winther1980, Matsuo2008, self:vmkdv, self:defocus} we introduce a second auxiliary
variable, here $v := u_{xx} + 3u^2$. This choice is made here as it
will be able to
capture some difficult-to-discretise components of the variational
derivative of the energy in the finite element space. Namely the nonlinear term and third
derivative of the primal problem \eqref{eqn:kp-w}. This leads us to
seek the triple $\bc{u, v, w}$ such that
\begin{equation} \label{eqn:mixed-system}
  \begin{split}
    0 &= u_t + v_x + 3 \sigma^2 w_y
    \\
    0 &= v - 3 u^2 - u_{xx}
    \\
    0 &= w_x - u_y, \qquad \int_{\Ox} w \di{x} = 0
        .
  \end{split}
\end{equation}
Similarly to \cite{self:vmkdv}, the fact that $\pin$
can be ``localised'' through the auxiliary variable $w$ allows for
its approximation by Galerkin methods.

\begin{remark}[The energy of \kp does not lead to stability in a
  norm] \label{rem:unsigned}

  For the discretisation of a conservative PDE, having the energy
  induce a norm is incredibly useful. Not only does one immediately
  obtain stability results, but, following energy arguments, error
  bounds may be derived. Unfortunately, the energy of \kp is not
  signed \cite{Klein2015}. For KdV-type equations a signed energy
  follows from a defocusing nonlinearity of even degree in the energy,
  as in \cite{self:defocus}, and the same would hold for a similar
  defocusing form of \kpone (where $\sigma^2 = -1$).

  While the energy of \kpone remains unsigned, we heuristically expect to be able to
  control the solution, due to the comparative magnitudes of $u_{x}$
  and $u$. For \kptwo, i.e., when $\sigma^2=1$, the energy gives no
  such control. Focusing on the quadratic components of $\mathcal{F}_3$ we
  observe the indefiniteness of
  $\frac12 \norm{}{u_x}^2 - \frac32 \norm{}{w}^2$.
  We note that the quadratic energy of a Fourier mode with wave numbers $(k,
  \ell)$, $k \neq 0$, has the sign of $k^4 - 3 \sigma^2 \ell^2$, which
  for \kptwo changes at $\ell^2 = \frac{k^4}{3}$. This presents a
  difficulty when discussing the stability of our scheme, which we shall
  return to in \S\ref{sec:full} and \S\ref{sec:numerics}.

\end{remark}

\subsection{Exact solutions to the \kp equation} \label{sec:exact}

For completeness, we state the two families of exact solutions we later
use to benchmark our scheme. Both are periodic on $\Omega$ with
$\int_{\Ox} u \di{x}$ independent of $t$ and $y$, so they satisfy
\eqref{eqn:mean}.

\emph{Oblique cnoidal waves.} For $a \in \real$, $m \in (0,1)$ and
integers $n_x \neq 0$ and $n_y$, let $k_x = 2 n_x K(m) / L_x$ and
$k_y = 2 n_y K(m) / L_y$, where $K(m)$ is the complete elliptic integral
of the first kind. Then
\begin{equation} \label{eqn:cnoidal}
  u = a + 2 m k_x^2 \operatorname{cn}^2\bc{k_x x + k_y y - \omega t; m},
  \qquad
  \omega = k_x \bs{6 a + 4 k_x^2 (2m - 1)} + 3 \sigma^2 \frac{k_y^2}{k_x}
  ,
\end{equation}
solves \eqref{eqn:kp} for both \kpone and \kptwo, as $u - a$ is the cnoidal
wave of KdV
\cite{Korteweg1895} in the variable
$x + \eta y - (3 \sigma^2 \eta^2 + 6 a) t$, where $\eta = k_y / k_x$.

\emph{Genus two solutions.} For a symmetric positive definite
$2 \times 2$ matrix $H$ and $\vec \kappa, \vec \lambda, \vec \omega \in \real^2$,
let
\begin{equation} \label{eqn:theta}
  u = 2 \partial_x^2 \log{\Theta\bc{\vec \kappa x + \vec \lambda y + \vec \omega t}},
  \qquad
  \Theta(\vec z) = \sum_{\vec n \in \mathbb{Z}^2} \exp{-\pi \transpose{\vec n} H \vec n} \cos{2\pi \vec n \cdot \vec z}
  ,
\end{equation}
where $\Theta$ is the Riemann theta function \cite{Dubrovin1997}.
If the entries of $\vec \kappa$ and $\vec \lambda$ are integer multiples of
$1/L_x$ and $1/L_y$ respectively, then $u$ is periodic on $\Omega$ and
$w = 2 \partial_x \partial_y \log{\Theta}$. Additionally, $u$ solves
\eqref{eqn:kp} if, for some constant $c$,
\begin{equation} \label{eqn:bilinear}
  \bc{\mathrm{D}_x^4 + \mathrm{D}_x \mathrm{D}_t + 3 \sigma^2 \mathrm{D}_y^2 + c} \, \Theta \cdot \Theta = 0
  ,
\end{equation}
where $\mathrm{D}$ is the Hirota derivative \cite{Hirota2004}.
Collecting the coefficient of each lattice vector in
\eqref{eqn:bilinear} gives equivalent equations which are linear in
$(\vec \omega, c)$, and four of these are independent
\cite{Dubrovin1997}. Given $\vec\kappa$, $\vec\lambda$, $H_{11}$ and
$H_{22}$, we solve these equations by least squares for $H_{12}$,
$\vec \omega$ and $c$.

\section{Temporal discretisation} \label{sec:temporal}

For clarity of exposition, we shall consider the temporal and spatial
components of our discretisation independently, as our space-time
discretisation is a tensor product of the two. We shall
discretise temporally with a conforming finite element method in time,
which is often referred to as the continuous
Petrov-Galerkin \emph{(\cpg)} method
\cite{Hulme1972a}. Here, continuous piece-wise polynomials of
degree $q$ are used for the trial
space (a discrete subspace of $H^1$) and discontinuous
piece-wise polynomials of degree $q-1$ for the test space (a discrete
subspace of $L^2$). Our approach here follows the methodology
previously outlined in \cite[e.g.][]{Andrews2025a,self:multisym}.

\begin{definition}[Temporal finite element spaces] \label{def:temporal-spaces}

  Through partitioning our time interval into $N$ sub-intervals
  $0 = t_0 < t_1 < \ldots < t_N = T$, which we write as
  $\Int := (t_n, t_{n+1})$ with $\dt{n} := t_{n+1} - t_n$ for
  $0 \leq n \leq N-1$, we may define for $q \geq 1$ and a spatial Fr\'echet
  space $\shilbert$ the continuous and discontinuous finite element spaces
  \begin{equation}
    \begin{split}
      \trial{q}(\shilbert)
      & :=
      \left\{ Y \in C^0\bc{[0,T],\shilbert} : Y \big|_{\Int} \in \bpoly{q}(\Int,\shilbert),
        \text{ for } n = 0, \ldots, N-1 \right\}
      ,
      \\
      \test{q-1}(\shilbert)
      & :=
      \left\{ Y \in \leb{2}\bc{[0,T],\shilbert} : Y \big|_{\Int} \in \bpoly{q-1}(\Int,\shilbert),
        \text{ for } n = 0, \ldots, N-1 \right\}
      ,
    \end{split}
  \end{equation}
  where $\bpoly{q}(\Int,\shilbert)$ denotes the polynomials of degree
  at most $q$ on $\Int$ with values in $\shilbert$. On each $\Int$, we
  write $\tproj$ as the $\leb{2}(\Int)$ projection onto $\bpoly{q-1}(\Int)$,
  acting pointwise in space. In this section $\shilbert$ is the space
  of smooth periodic functions on $\Omega$.

\end{definition}

As $v = u_{xx} + 3 u^2$ and $w = \pin u_y$ are smooth whenever $u$ is,
we seek the three variables in one space of smooth functions.

\begin{definition}[Temporal discretisation] \label{def:temporal}

  Let $\tu(0) = u_0$ and
  $\tw(0) = \pin \partial_y u_0$. The temporal \cpg{}$(q)$ discretisation of
  \eqref{eqn:mixed-system} is then given by seeking
  $\tu, \tw \in \trial{q}(\shilbert)$ and
  $\tv \in \test{q-1}(\shilbert)$ such that, pointwise in $\Omega$, for
  each $n = 0, \ldots, N-1$ and all $\phi, \psi, \chi \in \bpoly{q-1}(\Int)$
  \begin{equation} \label{eqn:cpg-mixed-system}
    \begin{split}
      \int_{\Int} \bc{\tu_t + \tv_x + 3 \sigma^2 \tw_y} \phi \di{t}
      &= 0
      \\
      \int_{\Int} \bc{\tv - 3 \tu^2 - \tu_{xx}} \psi \di{t}
      &= 0
      \\
      \int_{\Int} \bc{\tw_x - \tu_y} \chi \di{t}
      &= 0,
      \qquad \int_{\Ox} \tw \di{x} = 0
      .
    \end{split}
  \end{equation}

\end{definition}

\begin{remark}[Treatment of $w$ in
  time] \label{rem:w-in-time}

  Readers familiar with cPG may note that our treatment of
  $\tw$ is
  unconventional. Indeed, if a variable is not differentiated in time, it is
  natural for it to live in a subspace of $L^2$. With this in mind,
  the natural choice is to place $\tv, \tw \in
  \test{q-1}(\shilbert)$. Here, we seek $\tw \in \trial{q}(\shilbert)$
  to simplify the computation of the discrete energy $\mathcal{F}_3$. As we
  will soon observe in Theorem
  \ref{the:cons-temporal}, the energy is conserved across the temporal
  nodes,
  and if we choose $\tw\in\test{q-1}(\shilbert)$, it will not have a
  unique value at the nodes. While a discrete energy would still
  be preserved, it would become significantly more expensive to
  compute. The cost of choosing $\tw\in\trial{q}(\shilbert)$ is the need to
  initialise simulations in $\tw$ as well as $\tu$.

\end{remark}

\begin{theorem}[Conservativity of the temporal discretisation] \label{the:cons-temporal}

  Let $\tu \in \trial{q}(\shilbert)$ solve
  \eqref{eqn:cpg-mixed-system}, then
  \begin{equation}
    \mathcal{F}_1(\tu(t_n)) = \mathcal{F}_1(u_0),
    \qquad
    \mathcal{F}_3(\tu(t_n)) = \mathcal{F}_3(u_0) \qquad \textrm{for } n = 0,\ldots,N
    .
  \end{equation}

\end{theorem}

\begin{proof}

  It suffices to show that
  $\mathcal{F}_i(\tu(t_{n+1})) - \mathcal{F}_i(\tu(t_n)) = 0$ for $i = 1, 3$
  and then the result follows inductively. For the mass, this follows from
  testing the first equation of \eqref{eqn:cpg-mixed-system} with $\phi = 1$
  and integrating over $\Omega$, as $\tv$ and $\tw$ are periodic. For the
  energy, we first show that $\tw = \pin \tu_y$ on $\Int$. Testing the third
  equation of
  \eqref{eqn:cpg-mixed-system} with $\chi$ each Lagrange basis polynomial of
  degree $q - 1$ at the $q$ Gauss points of $\Int$ gives $\tw_x = \tu_y$ at
  these points, as the $q$ point Gauss rule is exact on
  $\bpoly{2q-1}(\Int)$. By continuity and induction from $\tw(0) = \pin
  \partial_y u_0$, this also holds at $t_n$, and $\tw_x - \tu_y$ vanishes,
  since it is of degree $q$ in time with $q + 1$ zeros. As $\int_{\Ox} \tw
  \di{x} = 0$ by \eqref{eqn:cpg-mixed-system}, we have $\tw = \pin \tu_y$ on
  $\Int$. Differentiating in time we find that $\tw_t = \pin \partial_y
  \tu_t$ and, as $\pin \partial_y$ is symmetric,
  $\sinner{\tw, \tw_t} = \sinner{\pin \tw_y, \tu_t}$. This allows us to write
  \begin{equation}
    \begin{split}
      \mathcal{F}_3(\tu(t_{n+1})) - \mathcal{F}_3(\tu(t_n))
      &=
      \int_{\Int} \sinner{\tu_x, \tu_{xt}} - 3 \sigma^2 \sinner{\tw, \tw_t}
      - 3 \sinner{\tu^2, \tu_t} \di{t}
      \\
      &=
      \int_{\Int} \sinner{\frac{\delta \mathcal{F}_3(\tu)}{\delta \tu}, \tu_t} \di{t}
      =
      \int_{\Int} \sinner{\tproj \frac{\delta \mathcal{F}_3(\tu)}{\delta \tu}, \tu_t} \di{t}
      ,
    \end{split}
  \end{equation}
  through the fundamental theorem of calculus, integrating by parts,
  \eqref{eqn:vder} and inserting $\tproj$, as
  $\tu_t \in \bpoly{q-1}(\Int,\shilbert)$. By the second equation of
  \eqref{eqn:cpg-mixed-system}, $\tv = \tproj\bc{\tu_{xx} + 3 \tu^2}$, and
  we see that
  \begin{equation} \label{eqn:vder-cpg}
    \tproj \frac{\delta \mathcal{F}_3(\tu)}{\delta \tu}
    =
    - \tv - 3 \sigma^2 \tproj \pin \tw_y
    ,
    \qquad
    \partial_x \tproj \frac{\delta \mathcal{F}_3(\tu)}{\delta \tu}
    =
    - \tv_x - 3 \sigma^2 \tproj \tw_y
    ,
  \end{equation}
  where the second identity holds as $\int_{\Ox} \tw_y \di{x} = 0$. Testing
  the first equation of
  \eqref{eqn:cpg-mixed-system} at each point of $\Omega$ with
  $\phi = \tproj \frac{\delta \mathcal{F}_3(\tu)}{\delta \tu}$ and again
  inserting $\tproj$,
  \begin{equation}
    \begin{split}
      \mathcal{F}_3(\tu(t_{n+1})) - \mathcal{F}_3(\tu(t_n))
      &=
      - \int_{\Int} \sinner{\tproj \frac{\delta \mathcal{F}_3(\tu)}{\delta \tu},
        \tv_x + 3 \sigma^2 \tproj \tw_y} \di{t}
      \\
      &=
      \int_{\Int} \sinner{\tproj \frac{\delta \mathcal{F}_3(\tu)}{\delta \tu},
        \partial_x \tproj \frac{\delta \mathcal{F}_3(\tu)}{\delta \tu}} \di{t}
      =
      0
      ,
    \end{split}
  \end{equation}
  by \eqref{eqn:vder-cpg} and the skew-symmetry of $\partial_x$, concluding
  the proof.

\end{proof}

\begin{remark}[Relation to energy preserving integrators] \label{rem:epcm}

      As $\tu_t$ and $\tv$ are of degree $q - 1$ in time, the first two
      equations of \eqref{eqn:cpg-mixed-system} state that
      $\tu_t = - \tv_x - 3 \sigma^2 \tproj \tw_y$ where $\tv =
      \tproj\bc{\tu_{xx} + 3 \tu^2}$. Given $\tw(0) = \pin \partial_y u_0$,
      we see from the proof of Theorem~\ref{the:cons-temporal} and
      \eqref{eqn:w} that the third equation holds if and only if $\tw = \pin
      \tu_y$. Then, as $\int_{\Ox} \tw_y \di{x} = 0$ for each $y$, the first
      equation is equivalent to
      \begin{equation} \label{eqn:cpg-ham}
        \tu_t = \partial_x \tproj \frac{\delta \mathcal{F}_3(\tu)}{\delta \tu}
        .
      \end{equation}
      Thus, with exact temporal integrals, \cpg{}$(q)$ falls within the
      energy preserving framework of geometric numerical integration for
      Hamiltonian ODEs. 
      If we integrate inexactly,
      then $\mathcal{F}_3$ is no longer
      preserved, although exact quadrature is possible as $\mathcal{F}_3$ is
      polynomial. With only $q$ Gauss points, \cpg{}$(q)$ is a Gauss-Legendre
      collocation method \cite{Hulme1972a} and does not integrate the nonlinear term in
      \eqref{eqn:cpg-mixed-system} exactly. The resulting method is
      symplectic and preserves quadratic invariants temporally, but not
      $\mathcal{F}_3$ \cite{Hairer2006}.

    \end{remark}

    \begin{remark}[The lowest order temporal scheme] \label{rem:cpg1}

  For $q = 1$ the trial functions are linear on $\Int$ and the test
  functions constant. We write $\fdop{Y}^n := Y(t_n)$ for functions in the trial
  space, $\nplush{\fdop{Y}} := \frac12 \bc{\fdop{Y}^n + \fdop{Y}^{n+1}}$ and $\fdv^{n+1}$ for the
  constant value of $\tv$ on $\Int$. Evaluating the temporal integrals
  exactly, with $\tw = \pin \tu_y$ as in Remark~\ref{rem:epcm},
  \eqref{eqn:cpg-mixed-system} reduces to a classical time stepping scheme.
  Given $\fdu^0 = u_0$ and
  $\fdw^0 = \pin \partial_y u_0$, for $n = 0, \ldots, N-1$ find $\bc{\fdu^{n+1}, \fdv^{n+1}, \fdw^{n+1}}$ such that
  \begin{equation} \label{eqn:temp-mixed-system}
    \begin{split}
      \frac{\fdu^{n+1} - \fdu^n}{\dt{n}} + \fdv_x^{n+1} + 3 \sigma^2 \nplush{\fdw_y}
      &= 0
      \\
      \fdv^{n+1} - \bc{(\fdu^n)^2 + \fdu^n \fdu^{n+1} + (\fdu^{n+1})^2} - \nplush{\fdu_{xx}}
      &= 0
      \\
      \fdw_x^{n+1} - \fdu_y^{n+1} &= 0, \qquad \int_{\Ox} \fdw^{n+1} \di{x} = 0
      .
    \end{split}
  \end{equation}
  This resembles a Crank-Nicolson discretisation. However, the
  treatment of the nonlinearity is different, as is required to
  preserve the cubic energy. The scheme \eqref{eqn:temp-mixed-system} is
  formally of second order, and is the average vector field method
  \cite{Quispel2008,Celledoni2012} applied to the
  Hamiltonian form of the problem.

\end{remark}

\section{Spatial discretisation} \label{sec:spatial}

In this section we describe the spatial discretisation of \eqref{eqn:kp},
analyse the discrete antiderivative it requires and show that the scheme
conserves an energy functional consistent with that of the original PDE. The
discretisation is a tensor product of one-dimensional finite element spaces
in $x$ and $y$. We make this choice so the discrete derivatives in $x$
and $y$ commute, which is crucial for the discretised Hamiltonian
structure. Throughout, we assume that the spatial mesh is \emph{uniform}
in $x$ and $y$ independently.

For the remainder of this work, we will abuse notation and reuse
capital Latin letters to denote spatially discrete (and temporally
continuous) trial functions, and lower-case Greek letters discrete test
functions.

\begin{definition}[Finite element spaces] \label{def:fes}

  We partition $\Ox$ and $\Oy$ into $M_x$ and $M_y$ uniform elements
  of lengths $\dx{x} := L_x / M_x$ and $\dx{y} := L_y / M_y$
  respectively, and write $x_m$ for the nodes and
  $\selement{m} := (x_m, x_{m+1})$ for the elements in $x$ (and
  similarly for $y$). Let $\bpoly{k}(\selement{})$ denote the space of
  polynomials of degree at most $k$ on an element $\selement{}$, then
  the \emph{continuous} periodic finite element spaces in each
  direction are
  \begin{equation}
    \fesx := \left\{ \su \in C^0(\Ox) : \su \big|_{\selement{}} \in \bpoly{p}(\selement{}) \right\},
    \qquad
    \fesy := \left\{ \su \in C^0(\Oy) : \su \big|_{\selement{}} \in \bpoly{r}(\selement{}) \right\}
    ,
  \end{equation}
  of degrees $p$ and $r$. We define the tensor product space and the
  \emph{multiplier space} as
  \begin{equation}
    \fes := \fesx \otimes \fesy,
    \qquad
    \mult := \real \otimes \fesy \subset \fes
    ,
  \end{equation}
  where $\mult$ consists of the functions in $\fes$ which are constant in
  $x$. We will write $N_x := \dim \fesx = p M_x$, and similarly for $y$.

\end{definition}

The uniform mesh is not required to conserve the mass and energy, but will be
needed to study the linearisation of our scheme in \S\ref{sec:full}. For
$\su, \phi \in \fes$ we define the bilinear
forms
\begin{equation} \label{eqn:forms}
  \gx{\su, \phi} := \sinner{\su_x, \phi},
  \qquad
  \gy{\su, \phi} := \sinner{\su_y, \phi},
  \qquad
  \ax{\su, \phi} := \sinner{\su_x, \phi_x}
  ,
\end{equation}
where $\sinner{\cdot,\cdot}$ is the $\leb{2}(\Omega)$ inner product,
and note that $g_x$ and $g_y$ are skew-symmetric on $\fes$ by
periodicity. Further, we define $\Dx, \Dy, \mathcal{A} : \fes \to
\fes$ as the
discrete operators such that $\sinner{\Dx \su, \phi} = \gx{\su, \phi}$,
$\sinner{\Dy \su, \phi} = \gy{\su, \phi}$ and
$\sinner{\mathcal{A} \su, \phi} = \ax{\su, \phi}$ for all $\phi \in
\fes$. The operators
$\Dx$ and $\Dy$ are skew-adjoint, and by the tensor structure
of $\fes$ they commute. Additionally, we write $\Pi_\fes$ and $\Pi_\mult$ as the
$\leb{2}$ projections onto $\fes$ and $\mult$, where
$\Pi_\mult \su = \frac{1}{L_x} \int_{\Ox} \su \di{x}$. 

With this notation in mind, we can now propose our spatial
discretisation of \eqref{eqn:mixed-system}, where the constraint $\int_{\Ox} w \di{x} = 0$ is
enforced through a Lagrange multiplier.

\begin{definition}[Spatially discrete scheme] \label{def:scheme-sd}

  Our spatially discrete scheme is given by seeking $\su, \sv, \sw \in \fes$
  and $\Lambda \in \mult$ such that
  \begin{equation} \label{eqn:spatial-mixed}
    \begin{split}
      \sinner{\su_t, \phi} + \gx{\sv, \phi} - 3 \sigma^2 \gy{\phi, \sw}
      &= 0
      \qquad \forall \phi \in \fes
      \\
      \sinner{\sv - 3 \su^2, \psi} + \ax{\su, \psi}
      &= 0
      \qquad \forall \psi \in \fes
      \\
      \gx{\sw, \chi} - \gy{\su, \chi} + \sinner{\Lambda, \chi}
      &= 0
      \qquad \forall \chi \in \fes
      \\
      \sinner{\sw, \beta}
      &= 0
      \qquad \forall \beta \in \mult
      ,
    \end{split}
  \end{equation}
  subject to the initial data $\su(0) = \interpolant u_0$, where
  $\interpolant$ denotes the interpolant into $\fes$.

\end{definition}

The main technicalities of this scheme arise through our
discretisation of the antiderivative $\pin$, as the discrete operator is
nonlocal and may not always be uniquely defined.

\begin{definition}[Discrete antiderivative] \label{def:antid}

  Given $G \in \fes$, we seek $(\sw, \Lambda) \in \fes \times \mult$ such
  that
  \begin{equation} \label{eqn:antid}
    \begin{split}
      \gx{\sw, \chi} + \sinner{\Lambda, \chi} &= \sinner{G, \chi}
      \qquad \forall \chi \in \fes
      \\
      \sinner{\sw, \beta} &= 0
      \qquad \forall \beta \in \mult
      .
    \end{split}
  \end{equation}
  When \eqref{eqn:antid} is uniquely solvable we write $\sw = \antid G$.

\end{definition}

We will see that, by Lemma~\ref{lem:antid}, $\antid$ acts only in $x$, inverts $\Dx$ on
$\mult^\perp$ and vanishes on $\mult$, so it is the pseudo-inverse
of $\Dx$ (the discrete counterpart of $\pin$).
To examine when this operator is well defined, we consider the
kernel of \eqref{eqn:antid}. If $G = 0$, choosing $\chi = \Lambda$ tells
us that $\Lambda = 0$, as $\gx{\sw, \Lambda} = - \gx{\Lambda, \sw} = 0$ for
$\Lambda \in \mult$.
The system \eqref{eqn:antid} then reduces to finding a function $\sw$ in the
kernel
of $\Dx$ which is orthogonal to $\mult$. As functions in $\mult$ are
constant in $x$, they are always in this kernel. Thus, the square system
\eqref{eqn:antid} is uniquely solvable if and only if no non-zero function
in the kernel of $\Dx$ is orthogonal to $\mult$, that is, if and only if the
kernel of $\Dx$ is $\mult$.

While the kernel of $\partial_x$ only contains functions which are
constant in $x$, the kernel of $\Dx$ may be larger. Let
$\ell_k \in \bpoly{k}(-1,1)$ denote the $k$-th Legendre polynomial and
$\ell_{m,k}(x) := \ell_k \bc{2 (x - x_m) / \dx{x} - 1}$ its
transformation to $\selement{m}$. As
$\gx{\sw, \phi} = - \sinner{\sw, \phi_x}$ and $\ell_{m,p}$ is orthogonal
to polynomials of degree $p - 1$, the kernel contains all functions in
$\fesx \subset \fes$ which are non-zero multiples of $\ell_{m,p}$ on each
$\selement{m}$. As $\ell_p(\pm 1) = (\pm 1)^p$, for $p$ even such
functions exist on every mesh, while for $p$ odd continuity holds if and
only if the multiples on neighbouring elements differ only in sign, which
on a periodic domain is only possible if $M_x$ is even.
Similar conditions are required for discontinuous elements
in \cite[Remark~3.9]{self:defocus}.
For continuous elements we now prove the following.

\begin{lemma}[Kernel of the discrete derivative] \label{lem:kernel}

  Let $N_x$ be odd, then the kernel of $\Dx$ is $\mult$. If instead $N_x$
  is even, then the kernel of $\Dx$ is
  $\operatorname{span}\{1, Z\} \otimes \fesy$, where $Z \in \fesx$ is
  given by
  \begin{equation} \label{eqn:mode}
    Z \big|_{\selement{m}} := (-1)^{p m} \ell_{m,p}
    \qquad
    \text{for } m = 0, \ldots, M_x - 1
    .
  \end{equation}

\end{lemma}

\begin{proof}

  As $\fes$ is a tensor product and $\Dx$ does not have any action in
  $y$, it is sufficient to consider functions $Y \in \fesx$ such that
  $\int_{\Ox} Y_x \phi \di{x} = 0$ for all $\phi \in \fesx$. We can write
  $Y \big|_{\selement{m}} = \sum_{k=0}^p \alpha_{m,k} \ell_{m,k}$ for
  $m = 0, \ldots, M_x - 1$. For $k = 1, \ldots, p-1$ each $\ell_{m,k}$ has
  zero mean (unlike $\ell_{m,0}$) and degree at most $p - 1$ (unlike
  $\ell_{m,p}$), so we can choose
  $\phi \in \fesx$ such that $\phi_x = \ell_{m,k}$ on $\selement{m}$ and
  $\phi = 0$ elsewhere. Through integration by parts we have that
  \begin{equation}
    0
    =
    \int_{\Ox} Y_x \phi \di{x}
    =
    - \int_{\selement{m}} Y \phi_x \di{x}
    =
    - \int_{\selement{m}} Y \ell_{m,k} \di{x}
    ,
  \end{equation}
  so by the orthogonality of the Legendre polynomials we can conclude that
  $\alpha_{m,k} = 0$ for $k = 1, \ldots, p-1$, and hence
  $Y = \alpha_m \ell_{m,p} + c_m$ on $\selement{m}$, where
  $\alpha_m := \alpha_{m,p}$ and $c_m := \alpha_{m,0}$. Now choosing $\phi$
  to be the piece-wise linear hat function at $x_m$ we find that
  \begin{equation} \label{eqn:hat}
    \begin{split}
      0
      =
      \int_{\Ox} Y_x \phi \di{x}
      & =
      \alpha_{m-1} \int_{\selement{m-1}} (\ell_{m-1,p})_x \phi \di{x}
      + \alpha_m \int_{\selement{m}} (\ell_{m,p})_x \phi \di{x}
      \\
      & =
      \alpha_{m-1} \ell_{m-1,p}(x_m) - \alpha_m \ell_{m,p}(x_m)
      =
      \alpha_{m-1} - (-1)^p \alpha_m
      ,
    \end{split}
  \end{equation}
  as $\phi_x$ is constant on each element and $\ell_{m,p}$ has zero mean,
  through integration by parts and properties of the Legendre
  polynomials. Continuity of $Y$ at $x_m$, that is
  $\alpha_{m-1} + c_{m-1} = (-1)^p \alpha_m + c_m$, together with
  \eqref{eqn:hat} then gives $c_m = c_{m-1}$, so $c_m = c_0$ for all $m$.
  Taking into account all nodes, we find that
  $\alpha_m = (-1)^{p m} \alpha_0$ and, as $\Ox$ is periodic,
  $\alpha_0 = (-1)^{p M_x} \alpha_0$. If $N_x = p M_x$ is odd, then
  $\alpha_0 = - \alpha_0$, so $\alpha_0 = 0$, every $\alpha_m$ vanishes and
  $Y = c_0$ is constant. If $N_x$ is even, then $\alpha_0$ is arbitrary and
  $Y = \alpha_m \ell_{m,p} + c_0 = \alpha_0 Z + c_0$ on each $\selement{m}$.
  We note that $Z$ is continuous at $x_m$, since
  $(-1)^{p (m-1)} = (-1)^p (-1)^{p m}$, and also at $x_0 = x_{M_x}$, as
  $N_x$ is even. Thus, $Z \in \fesx$ and
  $\int_{\Ox} Z_x \phi \di{x} = - \int_{\Ox} Z \phi_x \di{x} = 0$ for all
  $\phi \in \fesx$ by the orthogonality of the Legendre polynomials, so $Z$
  is in the kernel, concluding the proof.

\end{proof}

By Lemma~\ref{lem:kernel}, $\su$ determines $\sw$ in \eqref{eqn:spatial-mixed}
if and only if $N_x$ is odd, leading us to the following result.

\begin{lemma}[Existence and uniqueness of the spatially discrete scheme] \label{lem:exist-sd}

  Let $N_x$ be odd. Then, for given initial data $\su(0) \in \fes$, the
  spatially discrete scheme \eqref{eqn:spatial-mixed} either has a unique
  solution $\su \in C^1([0,T],\fes)$ or, for some $t^* \in (0,T]$, a unique
  solution $\su \in C^1([0,t^*),\fes)$ with $\norm{}{\su(t)} \to \infty$ as
  $t \to t^*$.

\end{lemma}

\begin{proof}

  We begin by eliminating the auxiliary variables. The
  second equation of \eqref{eqn:spatial-mixed} uniquely determines
  $\sv = \Pi_\fes\bc{3 \su^2} - \mathcal{A} \su$. The third and fourth
  equations are \eqref{eqn:antid} with $G = \Dy \su$, so through
  Lemma~\ref{lem:kernel} they uniquely determine $\sw = \antid \Dy \su$ and
  $\Lambda$. As $g_y$ is skew-symmetric, the first equation becomes
  $\sinner{\su_t + \Dx \sv + 3 \sigma^2 \Dy \sw, \phi} = 0$ for all
  $\phi \in \fes$. This allows us to write the scheme equivalently as the ODE
  \begin{equation} \label{eqn:ode-sd}
    \su_t = \Phi(\su),
    \qquad
    \Phi(\su) := - \Dx \sv - 3 \sigma^2 \Dy \sw
    ,
  \end{equation}
  whose right hand side $\Phi$ is a quadratic polynomial in $\su$, as $\sv$ is
  quadratic and $\sw$ is linear in $\su$. Thus, $\Phi$ is locally Lipschitz, and we
  may now invoke the Picard-Lindel\"of theorem, yielding a unique solution.
  This solution can be continued to $[0,T]$ unless
  $\norm{}{\su(t)} \to \infty$ as $t \to t^*$ for some $t^* \in (0,T]$, concluding
  the proof.

\end{proof}

\begin{remark}[The parity condition in practice] \label{rem:parity}

  The condition that $N_x$ be odd holds if and only if both $p$ and
  $M_x$ are odd.  Similar restrictions to an odd number of points appear for
  compact finite difference antiderivatives, see for example
  \cite{Chehab2016}.

\end{remark}

\begin{remark}[Problems when $N_x$ is even] \label{rem:even}

  When $N_x$ is even, the third equation of \eqref{eqn:spatial-mixed}
  constrains $\su$. Choosing $\chi = Z \beta$ with
  $Z$ given by \eqref{eqn:mode} and $\beta \in \mult$ we find that
  \begin{equation} \label{eqn:constraint}
    \gy{\su, Z \beta} = 0
    \qquad \forall \beta \in \mult
    ,
  \end{equation}
  as $Z \beta$ is in the kernel of $\Dx$ and orthogonal to
  $\mult$. In general the initial data $\su(0)$ does not satisfy
  \eqref{eqn:constraint}, and \eqref{eqn:spatial-mixed} then has no
  solution. Examples are the bent line soliton \eqref{eqn:bent} with
  $M_x = 24$, $M_y = 21$, and the cnoidal wave and genus two solution of
  Table~\ref{tab:exact} with $M_x = 8$, $M_y = 9$.

\end{remark}

\begin{lemma}[Properties of the discrete antiderivative] \label{lem:antid}

  Let $N_x$ be odd. Then the discrete antiderivative
  \eqref{eqn:antid} is uniquely solvable. Writing its action as
  $\antid$, for all $F, G \in \fes$
  \begin{enumerate}[(i)]
  \item $\antid$ is skew-adjoint, i.e., 
    $\sinner{\antid G, F} = - \sinner{G, \antid F}$.
  \item $\Dx \antid G = \antid \Dx G = G - \Pi_\mult G$.
  \item $\antid$ and $\Pi_\mult$ commute with $\Dy$, and
    $\Pi_\mult \antid = \Pi_\mult \Dx = 0$.
  \item $\antid \Dy$ is self-adjoint.
  \end{enumerate}

\end{lemma}

\begin{proof}

  For $N_x$ odd, we can write \eqref{eqn:antid} in operator form as finding
  $(\sw, \Lambda) \in \fes \times \mult$ such that
  \begin{equation} \label{eqn:antid-op}
    \Dx \sw + \Lambda = G,
    \qquad
    \Pi_\mult \sw = 0
    ,
  \end{equation}
  which is uniquely solvable by
  Lemma~\ref{lem:kernel}. Testing the first equation with $\beta \in \mult$
  tells us that $\sinner{\Lambda, \beta} = \sinner{G, \beta}$ (as
  $\sinner{\Dx \sw, \beta} = - \sinner{\sw, \Dx \beta} = 0$), so
  $\Lambda = \Pi_\mult G$. Thus, for any data $G \in \fes$, the unique solution
  of \eqref{eqn:antid-op} is
  \begin{equation} \label{eqn:antid-sol}
    (\sw, \Lambda) = (\antid G, \Pi_\mult G)
    .
  \end{equation}

  We begin by considering (i). Applying \eqref{eqn:antid-sol} to \eqref{eqn:antid-op} with data $F$
  and $G$, we find that
  \begin{equation}
    \begin{split}
      \sinner{\antid G, F}
      & =
      \sinner{\antid G, \Dx \antid F + \Pi_\mult F}
      =
      \sinner{\antid G, \Dx \antid F}
      \\
      & =
      - \sinner{\Dx \antid G, \antid F}
      =
      - \sinner{\Dx \antid G + \Pi_\mult G, \antid F}
      =
      - \sinner{G, \antid F}
      ,
    \end{split}
  \end{equation}
  as $\Dx$ is skew-adjoint and both $\antid G$ and $\antid F$ are orthogonal
  to $\mult$ by \eqref{eqn:antid-op}.

  To show (ii), we note that $\Dx \antid G = G - \Pi_\mult G$ by
  \eqref{eqn:antid-sol}. It remains to show the same for $\antid \Dx G$. As
  $\Pi_\mult G$ is in the kernel of $\Dx$, we have
  $\Dx \bc{G - \Pi_\mult G} = \Dx G$ and $\Pi_\mult \bc{G - \Pi_\mult G} = 0$.
  That is to say, the pair $(G - \Pi_\mult G, 0)$ solves \eqref{eqn:antid-op}
  with data $\Dx G$. By uniqueness and \eqref{eqn:antid-sol} this pair is
  $(\antid \Dx G, \Pi_\mult \Dx G)$, so (ii) holds and $\Pi_\mult \Dx = 0$.

  To show (iii), we note that $\Pi_\mult \antid = 0$ by \eqref{eqn:antid-op}
  and that $\Pi_\mult \Dx = 0$ as shown above. It remains to show that
  $\antid$ and $\Pi_\mult$ commute with $\Dy$. This follows from the tensor
  structure of $\fes$, as $\antid$ and $\Pi_\mult$ act only in $x$ and $\Dy$
  acts only in $y$.
  
  Finally, $\antid \Dy$ is self-adjoint as
  \begin{equation}
    \sinner{\antid \Dy G, F}
    =
    - \sinner{\Dy G, \antid F}
    =
    \sinner{G, \Dy \antid F}
    =
    \sinner{G, \antid \Dy F}
    ,
  \end{equation}
  through (i), the skew-adjointness of $\Dy$ and (iii), allowing us to
  conclude.

\end{proof}

We now turn our attention to the conservation properties of our
scheme. In line with \eqref{eqn:invariants}, for $N_x$ odd and
$\su \in \fes$ we define the discrete mass, momentum and energy as
\begin{equation} \label{eqn:hamh}
  \begin{split}
    \mathcal{F}_{1,h}(\su)
    & :=
    \sinner{\su, 1},
    \qquad
    \mathcal{F}_{2,h}(\su)
    :=
    \frac12 \sinner{\su, \su},
    \\
    \hamh(\su)
    & :=
    \frac12 \ax{\su, \su} - \frac32 \sigma^2 \sinner{\sw, \sw} - \sinner{\su^3, 1},
    \qquad
    \sw := \antid \Dy \su
    .
  \end{split}
\end{equation}

For $N_x$ odd the spatially discrete scheme \eqref{eqn:spatial-mixed} is the
ODE \eqref{eqn:ode-sd}. The following lemma tells us that
this ODE has a Hamiltonian structure of the form \eqref{eqn:ham}, with the
skew-adjoint $\Dx$ as its Poisson operator. Similarly to the proof of
Proposition~\ref{pro:cons}, conservation of energy will then
follow from the skew-adjointness of $\Dx$.

\begin{lemma}[The spatial operator is Hamiltonian] \label{lem:ham}

  Let $N_x$ be odd and let $\su, \sv, \sw \in \fes$ and $\Lambda \in \mult$
  satisfy \eqref{eqn:spatial-mixed}. Then
  $\sw = \antid \Dy \su$, $\Lambda = \Pi_\mult \Dy \su$ and
  \begin{equation} \label{eqn:ham-sd}
    \su_t
    =
    \Dx \frac{\delta \hamh(\su)}{\delta \su},
    \qquad
    \frac{\delta \hamh(\su)}{\delta \su}
    =
    \mathcal{A} \su - \Pi_\fes\bc{3 \su^2} - 3 \sigma^2 \bc{\antid \Dy}^2 \su
    ,
  \end{equation}
  where $\frac{\delta \hamh(\su)}{\delta \su} \in \fes$ is the
  representation of the first variation of $\hamh$ in $\fes$.

\end{lemma}

\begin{proof}

  The third and fourth equations of \eqref{eqn:spatial-mixed} are
  \eqref{eqn:antid} with $G = \Dy \su$, so $\sw = \antid \Dy \su$ and
  $\Lambda = \Pi_\mult \Dy \su$ by \eqref{eqn:antid-sol}.

  We now derive the expression for $\frac{\delta \hamh(\su)}{\delta \su}$ in
  \eqref{eqn:ham-sd}. For $\Psi \in \fes$, the first variation of $\hamh$ at
  $\su$ in the direction $\Psi$ is
  \begin{equation}
    \ax{\su, \Psi} - \sinner{3 \su^2, \Psi}
    - 3 \sigma^2 \sinner{\antid \Dy \su, \antid \Dy \Psi}
    =
    \sinner{\mathcal{A} \su - \Pi_\fes\bc{3 \su^2} - 3 \sigma^2 \bc{\antid \Dy}^2 \su, \Psi}
    ,
  \end{equation}
  as $a_x$ is symmetric, $\Psi \in \fes$ and $\antid \Dy$ is self-adjoint by
  Lemma~\ref{lem:antid}. As $\Psi$ is arbitrary, this gives the stated
  expression.

  It remains to show that $\su_t = \Dx \frac{\delta \hamh(\su)}{\delta \su}$.
  The second equation of \eqref{eqn:spatial-mixed} gives
  $\sv = \Pi_\fes\bc{3 \su^2} - \mathcal{A} \su$ and, as $\sw = \antid \Dy
  \su$, we find that
  \begin{equation}
    \su_t
    =
    - \Dx \sv - 3 \sigma^2 \Dy \sw
    =
    \Dx \bc{\mathcal{A} \su - \Pi_\fes\bc{3 \su^2}} - 3 \sigma^2 \Dy \antid \Dy \su
    .
  \end{equation}
  Comparing with \eqref{eqn:ham-sd}, it suffices to show that
  $\Dx \bc{\antid \Dy}^2 \su = \Dy \antid \Dy \su$.
  Lemma~\ref{lem:antid}(ii) with $G = \Dy \antid \Dy \su$ gives
  \begin{equation}
    \Dx \bc{\antid \Dy}^2 \su
    =
    \Dx \antid \bc{\Dy \antid \Dy \su}
    =
    \Dy \antid \Dy \su - \Pi_\mult \Dy \antid \Dy \su
    =
    \Dy \antid \Dy \su
    ,
  \end{equation}
  as $\Pi_\mult \Dy \antid = \Dy \Pi_\mult \antid = 0$ by
  Lemma~\ref{lem:antid}(iii), concluding the proof.

\end{proof}

\begin{theorem}[Conservativity of the spatially discrete scheme] \label{the:cons-sd}

  Let $N_x$ be odd and let $\su$ solve \eqref{eqn:spatial-mixed}, then
  \begin{equation}
    \ddt{} \mathcal{F}_{1,h}(\su) = 0,
    \qquad
    \ddt{} \hamh(\su) = 0,
    \qquad
    \ddt{} \Pi_\mult \su = 0
    .
  \end{equation}

\end{theorem}

\begin{proof}

  For the energy, Lemma~\ref{lem:ham} tells us that
  \begin{equation}
    \ddt{} \hamh(\su)
    =
    \sinner{\frac{\delta \hamh(\su)}{\delta \su}, \su_t}
    =
    \sinner{\frac{\delta \hamh(\su)}{\delta \su}, \Dx \frac{\delta \hamh(\su)}{\delta \su}}
    =
    0
    ,
  \end{equation}
  by the skew-adjointness of $\Dx$. For the mass and $\Pi_\mult \su$, applying
  $\Pi_\mult$ to \eqref{eqn:ham-sd} gives
  \begin{equation}
    \ddt{} \Pi_\mult \su
    =
    \Pi_\mult \Dx \frac{\delta \hamh(\su)}{\delta \su}
    =
    0
    ,
  \end{equation}
  by Lemma~\ref{lem:antid}(iii), and as $1 \in \mult$ we can conclude.
  
\end{proof}

\begin{remark}[Use of tensor product elements] \label{rem:tensor}

  Lemma~\ref{lem:antid}, and hence Lemma~\ref{lem:ham} and
  Theorem~\ref{the:cons-sd}, can be shown to hold
  whenever $\Dx$ and $\Dy$ commute, with $\mult$ taken to be the kernel of
  $\Dx$ (as $\Dy$ then leaves $\mult$ and $\mult^\perp$ invariant). In
  addition to tensor products, the two derivatives commute for
  piece-wise linear elements on a uniform triangulation with parallel
  diagonals. On general meshes they do not always commute, but conservation
  can be recovered through introducing additional auxiliary
  variables. Removing
  $-3 \sigma^2 \gy{\phi, \sw}$ from the first equation of
  \eqref{eqn:spatial-mixed} and adding $-3 \sigma^2 \gy{Q, \psi}$ to
  the second, with $Q = \antid \sw$ (in addition to a corresponding
  multiplier as required for Definition~\ref{def:antid}), makes the
  scheme Hamiltonian, and therefore energy conserving.

\end{remark}

\begin{remark}[The role of the multiplier] \label{rem:multiplier}

  By Theorem~\ref{the:cons-sd} the multiplier
  $\Lambda = \Pi_\mult \Dy \su = \Dy \Pi_\mult \su$ is independent of time,
  and it does not enter \eqref{eqn:ham-sd}. Similarly to the multiplier of
  a pure Neumann problem, it makes \eqref{eqn:spatial-mixed} square and
  nonsingular. Since it equals $\Dy \Pi_\mult \su(0)$, it depends only on
  the initial data, and vanishes if $\int_{\Ox} \su(0) \di{x}$ is
  independent of $y$ (as is the case for $\su(0) = \Pi_\fes u_0$ with $u_0$
  satisfying \eqref{eqn:mean}). The multiplier allows us to start from $\interpolant
  u_0$ in
  Definition~\ref{def:scheme-sd}, for which $\Lambda$ is in general
  non-zero.

\end{remark}

\begin{remark}[Deviation in momentum] \label{rem:poisson}

  Similarly to \cite{self:vmkdv}, the spatial
  discretisation being compatible with the Hamiltonian structure of
  the \kp equation does not lead to spatial conservation of quadratic
  invariants. In particular, the momentum
  $\mathcal{F}_{2,h}(\su)$ is not conserved in general. Indeed, differentiating
  the momentum in time, and noting that
  $\gy{\su, \sw} = \sinner{\Dx \sw + \Lambda, \sw} = 0$ by the third and
  fourth equations of \eqref{eqn:spatial-mixed} and the skew-adjointness of
  $\Dx$, we obtain
  \begin{equation}
    \begin{split}
      \ddt{} \mathcal{F}_{2,h}(\su)
      &=
      \sinner{\sv, \Dx \su} + 3 \sigma^2 \gy{\su, \sw}
      \\
      &=
      3 \sinner{\su^2, \Dx \su} - \ax{\su, \Dx \su}
      ,
    \end{split}
  \end{equation}
  which vanishes if $\su_x \in \fes$, i.e., if $\su_x$ is
  continuous. In general this is not the case, but in practice the
  deviation in momentum remains bounded over long time, as we shall see in
  \S\ref{sec:numerics:exact}.

\end{remark}

The deviation in Remark~\ref{rem:poisson} contains the quadratic term
$-\ax{\su, \Dx \su}$, which vanishes when $\Dx$ and $\mathcal{A}$ commute.
Indeed, as $\Dx$ is skew-adjoint and $\mathcal{A}$ is self-adjoint, we then
have
\begin{equation}
  \ax{\su, \Dx \su}
  =
  - \sinner{\Dx \mathcal{A} \su, \su}
  =
  - \sinner{\mathcal{A} \Dx \su, \su}
  =
  - \ax{\su, \Dx \su}
  .
\end{equation}
On our uniform periodic meshes they commute for $p = 1$, as the following
lemma shows, and the deviation then reduces to the cubic term
$3 \sinner{\su^2, \Dx \su}$. We use the commutation in \S\ref{sec:full} to
study the linearisation of our scheme.

\begin{lemma}[Commutation for $p = 1$] \label{lem:commute}

  Let $p = 1$. Then $\Dx \mathcal{A} = \mathcal{A} \Dx$.

\end{lemma}

\begin{proof}

  For $p = 1$ the coefficients of $\su \in \fesx$ are its nodal values, and as
  the mesh is uniform and periodic the mass, convection and stiffness matrices
  are circulant, each row being the previous one shifted by one node.
  Circulant matrices and their inverses commute, so $\Dx$ and $\mathcal{A}$
  (represented by the inverse of the mass matrix times the convection and
  stiffness matrices, respectively) commute on $\fesx$, and also on $\fes$ as
  both act only in $x$.

\end{proof}

\begin{remark}[Global solutions do not always exist] \label{rem:blowup}

  The second case of Lemma~\ref{lem:exist-sd} can occur. A conserved norm of
  $\su$ would bound the solution and rule this out, but the energy is unsigned
  and the momentum is not conserved, see Remarks~\ref{rem:unsigned}
  and~\ref{rem:poisson}. For example, let
  $p = 1$, $M_x$ be an odd multiple of three, and $
  \su(0)$ be
  independent of $y$, with $\int_{\Ox} \su(0) \di{x} = 0$ and nodal values $(a, b, c)$ repeating
  with period $3 \dx{x}$. As the solution is independent of $y$,
  \kpone and \kptwo coincide with $\sw = 0$, and by uniqueness the solution
  remains of this form, with nodal values $(a(t), b(t), c(t))$. These sum to
  zero for all time, as the mass $\mathcal{F}_{1,h}(\su) = \sinner{\su, 1}$ is a multiple of
  $a + b + c$ and is conserved by Theorem~\ref{the:cons-sd}. The energy is
  also conserved and, as $\sw = 0$, it is given by $\hamh(\su) = \frac12
  \norm{}{\su_x}^2 - \sinner{\su^3, 1}$. For such functions this is a
  positive multiple of
  \begin{equation}
    \nu^3 - (a + \nu)(b + \nu)(c + \nu),
    \qquad
    \nu := \frac{4}{\dx{x}^2}
    .
  \end{equation}
  The nodal values therefore remain on the level curve of this cubic
  through their initial values in the plane $a + b + c = 0$. If
  $\min(a, b, c) > - \nu$ initially, this curve is closed, so the solution
  is bounded and periodic in time. If $\min(a, b, c) < - \nu$, the curve is
  unbounded, and over time $\frac12 \norm{}{\su_x}^2$ and $\sinner{\su^3,
    1}$ will grow without bound while their difference stays fixed. Unless a
  nodal value equals $- \nu$,
  the curve contains no stationary point, so the solution blows up in finite
  time. We note that $\nu$
  is comparable to the amplitude of a soliton of width $\dx{x}$, which
  cannot be resolved on this mesh.

\end{remark}

\section{Space-time finite element discretisation} \label{sec:full}

In this section we combine the temporal discretisation of
\S\ref{sec:temporal} with the spatial discretisation of
\S\ref{sec:spatial}. We will
show that the resulting space-time scheme conserves the energy, and study its
solvability and the stability of its linearisation. With
Definitions~\ref{def:temporal-spaces} and \ref{def:scheme-sd} in mind, we
introduce the following method, writing $(\fu, \fv, \fw)$ for the fully
discrete solution.

\begin{definition}[Space-time scheme] \label{def:scheme}

  Our space-time scheme is given by seeking
  $\fu, \fw \in \trial{q}(\fes)$, $\fv \in \test{q-1}(\fes)$ and
  $\Lambda \in \test{q-1}(\mult)$ such that for each $n = 0, \ldots, N-1$
  \begin{equation} \label{eqn:dis-mixed-system-fd}
    \begin{split}
      \int_{\Int} \sinner{\fu_t, \phi} + \gx{\fv, \phi} - 3 \sigma^2 \gy{\phi, \fw} \di{t}
      &= 0
      \qquad \forall \phi \in \test{q-1}(\fes)
      \\
      \int_{\Int} \sinner{\fv - 3 \fu^2, \psi} + \ax{\fu, \psi} \di{t}
      &= 0
      \qquad \forall \psi \in \test{q-1}(\fes)
      \\
      \int_{\Int} \gx{\fw, \chi} - \gy{\fu, \chi} + \sinner{\Lambda, \chi} \di{t}
      &= 0
      \qquad \forall \chi \in \test{q-1}(\fes)
      \\
      \int_{\Int} \sinner{\fw, \beta} \di{t}
      &= 0
      \qquad \forall \beta \in \test{q-1}(\mult)
      \\
      \fu(0) &= \interpolant u_0,
      \qquad
      \fw(0) = \antid \Dy \fu(0)
      ,
    \end{split}
  \end{equation}
  where $\interpolant$ denotes the interpolant into $\fes$.

\end{definition}

On $\Int \times \Omega$ the variables $\fu$ and
$\fw$ therefore belong to the tensor product
$\bpoly{q}(\Int) \otimes \fesx \otimes \fesy$ of three one-dimensional
finite element spaces, of degrees $q$, $p$ and $r$, and we solve for one time slab at a
time.

\begin{lemma}[Structure of the space-time scheme] \label{lem:structure}

  Let $N_x$ be odd. Then $(\fu, \fv, \fw, \Lambda)$ solves
  \eqref{eqn:dis-mixed-system-fd} if and only if
  \begin{equation} \label{eqn:structure}
    \fw = \antid \Dy \fu,
    \qquad
    \fv = \tproj\bc{\Pi_\fes\bc{3 \fu^2} - \mathcal{A} \fu},
    \qquad
    \Lambda = \tproj \Pi_\mult \Dy \fu
    ,
  \end{equation}
  and $\fu \in \trial{q}(\fes)$ with $\fu(0) = \interpolant u_0$
  solves
  \begin{equation} \label{eqn:ham-fd}
    \fu_t = \Dx \tproj \frac{\delta \hamh(\fu)}{\delta \fu},
  \end{equation}
  where
  $
  \frac{\delta \hamh(\fu)}{\delta \fu}
  =
  \mathcal{A} \fu - \Pi_\fes\bc{3 \fu^2} - 3 \sigma^2 \bc{\antid
    \Dy}^2 \fu
  $.

\end{lemma}

\begin{proof}

  It suffices to restrict to an arbitrary $\Int$ with
  $\fw(t_n) = \antid \Dy \fu(t_n)$, as the result on $[0, T]$ then
  follows by continuity in time and induction from $\fw(0) = \antid \Dy
  \fu(0)$. As
  $\fu_t$, $\fv$ and $\Lambda$ are
  of degree $q - 1$ in time, we may write
  \eqref{eqn:dis-mixed-system-fd} on $\Int$ as
  \begin{equation} \label{eqn:scheme-op}
    \begin{split}
      \fu_t + \Dx \fv + 3 \sigma^2 \tproj \Dy \fw &= 0
      \\
      \fv - \tproj\bc{\Pi_\fes\bc{3 \fu^2} - \mathcal{A} \fu} &= 0
      \\
      \tproj \bc{\Dx \fw - \Dy \fu} + \Lambda &= 0
      \\
      \tproj \Pi_\mult \fw &= 0
      .
    \end{split}
  \end{equation}
  The second equation is the expression for $\fv$ in \eqref{eqn:structure}.

  We next identify $\Lambda$ and show that $\fw = \antid \Dy \fu$. Let
  $E := \fw - \antid \Dy \fu$, which vanishes at $t_n$. As
  $\Dx \antid \Dy \fu = \Dy \fu - \Pi_\mult \Dy \fu$, and
  $\Pi_\mult \antid = 0$ by Lemma~\ref{lem:antid}(ii) and (iii), the last two
  equations of \eqref{eqn:scheme-op} are
  \begin{equation} \label{eqn:structure-E}
    \tproj \Dx E + \Lambda - \tproj \Pi_\mult \Dy \fu = 0,
    \qquad
    \tproj \Pi_\mult E = 0
    .
  \end{equation}
  Applying $\Pi_\mult$ to the first gives $\Lambda = \tproj \Pi_\mult \Dy \fu$,
  as $\Pi_\mult$ commutes with $\tproj$, $\Pi_\mult \Dx = 0$ by
  Lemma~\ref{lem:antid}(iii), and $\Lambda$ takes values in
  $\mult$. Thus, the first equation reduces to
  $\tproj \Dx E = 0$. Temporally, \eqref{eqn:structure-E} then states that
  $\Dx E$ and $\Pi_\mult E$, of degree $q$ in time, are orthogonal to all
  polynomials of degree $q - 1$, or equivalently, as in the proof of
  Theorem~\ref{the:cons-temporal}, vanish at the $q$ Gauss points of $\Int$.
  As they also vanish at $t_n$, this gives them $q + 1$ zeros, so $\Dx E$ and
  $\Pi_\mult E$ vanish, that is, $\fw = \antid \Dy \fu$.

  It remains to show that the first equation of \eqref{eqn:scheme-op} is
  \eqref{eqn:ham-fd}. We see that
  \begin{equation} \label{eqn:structure-ut}
    \begin{split}
      \fu_t
      &=
      - \Dx \fv - 3 \sigma^2 \tproj \Dy \antid \Dy \fu
      \\
      &=
      \Dx \tproj\bc{\mathcal{A} \fu - \Pi_\fes\bc{3 \fu^2}
        - 3 \sigma^2 \bc{\antid \Dy}^2 \fu}
      =
      \Dx \tproj \frac{\delta \hamh(\fu)}{\delta \fu}
      ,
    \end{split}
  \end{equation}
  where the second equality uses the second equation of \eqref{eqn:scheme-op},
  the identity $\Dy \antid \Dy \fu = \Dx \bc{\antid \Dy}^2 \fu$ (see the proof
  of Lemma~\ref{lem:ham}) and that $\tproj$ commutes with $\Dx$.

  For the converse, we note that $\fv$, $\fw$ and $\Lambda$ given by
  \eqref{eqn:structure} belong to the spaces of Definition~\ref{def:scheme}. For
  these $E = 0$, so the last two equations of \eqref{eqn:scheme-op} hold by
  \eqref{eqn:structure-E}, and the second is the expression for $\fv$. The first
  equation is \eqref{eqn:ham-fd} by \eqref{eqn:structure-ut}, concluding the
  proof.

\end{proof}

\begin{theorem}[Conservativity of the fully discrete scheme] \label{the:cons-fd}

  Let $N_x$ be odd and $\fu$ be given by
  \eqref{eqn:dis-mixed-system-fd}. Then
  \begin{equation}
    \mathcal{F}_{1,h}(\fu(t_n)) = \mathcal{F}_{1,h}(\fu(0)),
    \quad
    \hamh(\fu(t_n)) = \hamh(\fu(0)),
    \quad
    \Pi_\mult \fu(t_n) = \Pi_\mult \fu(0) \quad \textrm{for } n = 0,\ldots,N
    .
  \end{equation}

\end{theorem}

\begin{proof}

  For the mass and energy, it suffices to show that
  $\mathcal{F}_{i,h}(\fu(t_{n+1})) - \mathcal{F}_{i,h}(\fu(t_n)) = 0$ for
  $i = 1, 3$ and then the result follows
  inductively. By Lemma~\ref{lem:structure}, $\fw = \antid \Dy \fu$
  on $\Int$ and $\fu$ solves
  \eqref{eqn:ham-fd}. For the energy, as in the proof of
  Theorem~\ref{the:cons-sd}, we find that
  \begin{equation}
    \begin{split}
      \hamh(\fu(t_{n+1})) - \hamh(\fu(t_n))
      &=
      \int_{\Int} \sinner{\frac{\delta \hamh(\fu)}{\delta \fu}, \fu_t} \di{t}
      =
      \int_{\Int} \sinner{\tproj \frac{\delta \hamh(\fu)}{\delta \fu}, \fu_t} \di{t}
      \\
      &=
      \int_{\Int} \sinner{\tproj \frac{\delta \hamh(\fu)}{\delta \fu},
        \Dx \tproj \frac{\delta \hamh(\fu)}{\delta \fu}} \di{t}
      =
      0
      ,
    \end{split}
  \end{equation}
  through the fundamental theorem of calculus, inserting $\tproj$, as
  $\fu_t \in \bpoly{q-1}(\Int,\fes)$, then \eqref{eqn:ham-fd} and finally the
  skew-adjointness of $\Dx$. For the mass and $\Pi_\mult \fu$, applying
  $\Pi_\mult$ to \eqref{eqn:ham-fd} gives $\ddt{} \Pi_\mult \fu = 0$ by
  Lemma~\ref{lem:antid}(iii), and as $1 \in \mult$ we can conclude.

\end{proof}

Since the energy is not signed (see Remark~\ref{rem:unsigned}),
Theorem~\ref{the:cons-fd} does not bound the solution. To study the
stability of our scheme we instead linearise it about a constant
$c \in \real$. Writing the solution as $c + \fu$, linearising replaces
$3 \fu^2$ by $6 c \fu$ for the perturbation $\fu$, up to a constant in the
kernel of $\Dx$. For $N_x$ odd the proof of Lemma~\ref{lem:structure} then
applies with $\Pi_\fes\bc{3 \fu^2}$ replaced by $6 c \fu$, and
\eqref{eqn:ham-fd} becomes $\fu_t = \tproj \mathcal{L}_c \fu$, where
\begin{equation} \label{eqn:Lc}
  \mathcal{L}_c
  :=
  \Dx \bc{\mathcal{S} - 6 c}
  ,
  \qquad
  \mathcal{S}
  :=
  \mathcal{A} - 3 \sigma^2 \bc{\antid \Dy}^2
  .
\end{equation}

\begin{definition}[Linearisation of the space-time scheme about a
  constant] \label{def:linear}

  Let $N_x$ be odd and $c \in \real$. The linearisation of our space-time
  scheme about $c$ is given by seeking $\fu \in \trial{q}(\fes)$ such that
  for each $n = 0, \ldots, N-1$
  \begin{equation} \label{eqn:linear-scheme}
    \int_{\Int} \sinner{\fu_t, \phi} \di{t}
    =
    \int_{\Int} \sinner{\mathcal{L}_c \fu, \phi} \di{t}
    \qquad
    \forall \phi \in \bpoly{q-1}(\Int, \fes)
    ,
  \end{equation}
  subject to initial data $\fu(0) \in \fes$. Similarly, the linearisation
  of the spatially discrete scheme about $c$ is $\su_t = \mathcal{L}_c \su$.

\end{definition}

As $\mathcal{L}_c$ does not depend on time, the integrands in
\eqref{eqn:linear-scheme} are of degree at most $2q - 1$ in time, and the $q$
point Gauss rule is exact on them. Following the argument made
in the proof of Theorem~\ref{the:cons-temporal}, the linearisation can be written as
$\fu_t = \mathcal{L}_c \fu$ at the $q$ Gauss points of each $\Int$, which is
Gauss-Legendre collocation, see Remark~\ref{rem:epcm}.

\begin{lemma}[Momentum of the linearisation for $p = 1$] \label{lem:momentum}

  Let $p = 1$ and $N_x$ be odd, and let $c \in \real$. Then for every
  $\fesy$ and every time step the linearisation \eqref{eqn:linear-scheme}
  about $c$ is uniquely solvable, and
  \begin{equation}
    \mathcal{F}_{2,h}(\fu(t_n)) = \mathcal{F}_{2,h}(\fu(0))
    \qquad \textrm{for } n = 0,\ldots,N
    .
  \end{equation}

\end{lemma}

\begin{proof}

  We write $\mathcal{L}_c$ from \eqref{eqn:Lc} as
  \begin{equation}
    \mathcal{L}_c
    =
    \Dx \mathcal{A} - 6 c \Dx - 3 \sigma^2 \Dy \antid \Dy
    ,
  \end{equation}
  using $\Dx \bc{\antid \Dy}^2 = \Dy \antid \Dy$ from the proof of
  Lemma~\ref{lem:ham}. Each term of $\mathcal{L}_c$ is skew-adjoint. This
  holds for $\Dx \mathcal{A}$ as $\Dx$ and $\mathcal{A}$ commute by
  Lemma~\ref{lem:commute}, for $\Dx$
  as $g_x$ is skew-symmetric, and for $\Dy \antid \Dy$ by
  Lemma~\ref{lem:antid}(i) and the skew-adjointness of $\Dy$. The
  linearisation is thus uniquely solvable for every time step, as
  Gauss-Legendre collocation is for skew-adjoint linear problems
  \cite[Theorems~IV.14.4 and~IV.14.5]{Hairer1996}.
  Taking $\phi = \tproj \fu$ in
  \eqref{eqn:linear-scheme} and noting that $\mathcal{L}_c$ commutes with
  $\tproj$,
  \begin{equation}
    \mathcal{F}_{2,h}(\fu(t_{n+1})) - \mathcal{F}_{2,h}(\fu(t_n))
    =
    \int_{\Int} \sinner{\fu_t, \tproj \fu} \di{t}
    =
    \int_{\Int} \sinner{\mathcal{L}_c \tproj \fu, \tproj \fu} \di{t}
    =
    0
    ,
  \end{equation}
  as $\fu_t \in \bpoly{q-1}(\Int,\fes)$, concluding the proof.

\end{proof}

As $\mathcal{F}_{2,h}(\fu) = \frac12 \norm{}{\fu}^2$, for $p = 1$ the
linearisation about any constant conserves the $\leb{2}$ norm at the nodes
$t_n$, so it is stable for \kpone and \kptwo on
every mesh in $y$ and for every time step.

To study the linearisation for every $p$, where $\Dx$ and $\mathcal{A}$ need
not commute, we use the eigenvalues of $\mathcal{L}_c$. If $X$ is an
eigenfunction with eigenvalue $\lambda$, then $e^{\lambda t} X$ solves the
spatially discrete linearisation $\su_t = \mathcal{L}_c \su$, and we will see in
Lemma~\ref{lem:linear} that the eigenvalues also determine the stability of the
space-time linearisation \eqref{eqn:linear-scheme}. As $\mathcal{L}_c$ does not
act in time, it suffices to consider functions $X \in \fes$ which do not depend
on time. As the
mesh is uniform, the translation $X \mapsto X(\cdot + \dx{x}, \cdot)$ maps
$\fes$ onto itself, and it leaves the forms in \eqref{eqn:forms} unchanged. Thus, this
translation commutes with $\Dx$, $\Dy$ and $\mathcal{A}$, and by uniqueness
also with $\antid$. For our stability analysis, we allow functions in $\fes$ to take
complex values,
with $\sinner{\cdot, \cdot}$ conjugate linear in its second argument, and for
real $\theta$ and $\mu$ we let
\begin{equation}
  \fesb{\theta, \mu}
  :=
  \left\{
    X \in \fes :
    X(x + \dx{x}, y) = e^{i \theta} X(x, y),
    \
    \Dy X = i \mu X
  \right\}
  .
\end{equation}
The translation preserves the inner product and commutes with the
skew-adjoint $\Dy$, so $\fes$ is the orthogonal sum of these spaces over
finitely many $(\theta, \mu)$, with $\theta \in 2 \pi \mathbb{Z} / M_x$. We use the eigenfunctions of $\Dy$ rather than a
translation in $y$, as $\Dy$ is the only operator of the linearisation acting
in $y$. As $\Dx$, $\mathcal{A}$ and $\antid$ act only in $x$, they commute with $\Dy$,
and as they also commute with the translation, they map each
$\fesb{\theta, \mu}$ to itself. Thus, $\mathcal{L}_c$ also maps each $\fesb{\theta, \mu}$ to itself, and as
$\Dy = i \mu$ there, \eqref{eqn:Lc} and Lemma~\ref{lem:antid}(ii) and (iii) give
\begin{equation} \label{eqn:Lc-block}
  \mathcal{L}_c
  =
  \Dx (\mathcal{A} - 6 c) + 3 \sigma^2 \mu^2 \antid
  \qquad
  \text{on } \fesb{\theta, \mu}
  .
\end{equation}
For each $\theta$, \eqref{eqn:Lc-block} acts as a $p \times p$ matrix in $x$,
and the mesh in $y$ enters only through the number $\mu$.

\begin{lemma}[Stability of the linearisation] \label{lem:linear}

  Let $N_x$ be odd and $c \in \real$, and consider the linearisation
  \eqref{eqn:linear-scheme} about $c$.
  \begin{enumerate}[(i)]
  \item If $\fes$ has a basis of eigenfunctions of $\mathcal{L}_c$ whose
    eigenvalues all have zero real part, then for every time step the
    linearisation is uniquely solvable and
    \begin{equation}
      \norm{}{\fu(t_n)}
      \leq
      C \norm{}{\fu(0)}
      \qquad
      \textrm{for } n = 0,\ldots, N
      ,
    \end{equation}
    where $C$ depends only on $c$ and the spatial discretisation.
  \item Let the linearisation be uniquely solvable. If $\mathcal{L}_c$ has an
    eigenvalue $\lambda$ with non-zero real part, then there exists a complex
    solution with $\fu(0) \neq 0$ and
    \begin{equation}
      \norm{}{\fu(t_{n+1})}^2
      \geq
      \bc{1 + \frac{2 \dt{n} \abs{\operatorname{Re}(\lambda)}}{\bc{1 + \dt{n} \abs{\lambda}}^2}}
      \norm{}{\fu(t_n)}^2
      \qquad
      \textrm{for } n=0,\ldots, N-1
      .
    \end{equation}
  \end{enumerate}

\end{lemma}

\begin{proof}

  We begin by considering a solution with $\mathcal{L}_c \fu = \lambda \fu$ for
  some $\lambda \in \mathbb{C}$. Then \eqref{eqn:linear-scheme} is
  $\fu_t = \tproj \mathcal{L}_c \fu = \lambda \tproj \fu$ on each $\Int$. Thus,
  \begin{equation} \label{eqn:mode-growth}
    \begin{split}
      \norm{}{\fu(t_{n+1})}^2 - \norm{}{\fu(t_n)}^2
      & =
      2 \operatorname{Re} \int_{\Int} \sinner{\fu_t, \fu} \di{t}
      \\
      & =
      2 \operatorname{Re} \int_{\Int} \sinner{\fu_t, \tproj \fu} \di{t}
      =
      2 \operatorname{Re}(\lambda) \int_{\Int} \norm{}{\tproj \fu}^2 \di{t}
      .
    \end{split}
  \end{equation}

  To show (i), we write $\fu = \sum_j \fu_j$, where $\fu_j$ is at all times a
  multiple of the $j$-th eigenfunction of the basis. Then
  \eqref{eqn:linear-scheme} decouples into one problem for each $\fu_j$. As the
  eigenvalues have zero real part, each problem is uniquely solvable for every
  time step \cite[Theorems~IV.14.4 and~IV.14.5]{Hairer1996}, and
  $\norm{}{\fu_j(t_n)} = \norm{}{\fu_j(0)}$ by \eqref{eqn:mode-growth}. Thus, the
  linearisation is uniquely solvable and
  $\norm{}{\fu(t_n)} \leq \sum_j \norm{}{\fu_j(t_n)} = \sum_j \norm{}{\fu_j(0)}
  \leq C \norm{}{\fu(0)}$, since the last sum is a norm of $\fu(0)$ that only
  depends on the basis, and norms on $\fes$ are equivalent.

  To show (ii), we note that the adjoint of $\mathcal{L}_c$ is
  $- (\mathcal{S} - 6 c) \Dx$, as $\mathcal{S}$ is self-adjoint by
  Lemma~\ref{lem:antid}(iv). It has the same eigenvalues as
  $- \Dx (\mathcal{S} - 6 c) = - \mathcal{L}_c$, so the complex conjugate of
  $- \lambda$ is also an eigenvalue of $\mathcal{L}_c$. The two have the same
  modulus and opposite real parts, so it suffices to consider
  $\operatorname{Re}(\lambda) > 0$. Let $\fu(0)$ be an eigenfunction with eigenvalue
  $\lambda$. As $\mathcal{L}_c$ acts only in space, $\mathcal{L}_c \fu$ and $\lambda \fu$ both
  solve \eqref{eqn:linear-scheme} with the same initial data. By uniqueness
  $\mathcal{L}_c \fu = \lambda \fu$, so \eqref{eqn:mode-growth} holds. It remains
  to bound its right hand side from below in terms of $\norm{}{\fu(t_n)}$. We write
  $\norm{\Int}{\cdot}$ for the norm of $\leb{2}(\Int; \leb{2}(\Omega))$. As
  $\fu - \fu(t_n)$ is zero at $t_n$, the stability of $\tproj$ and the Poincar\'e
  inequality give
  \begin{equation}
    \norm{\Int}{\tproj \bc{\fu - \fu(t_n)}}
    \leq
    \norm{\Int}{\fu - \fu(t_n)}
    \leq
    \dt{n} \norm{\Int}{\fu_t}
    =
    \dt{n} \abs{\lambda} \norm{\Int}{\tproj \fu}
    .
  \end{equation}
  As $\tproj$ preserves constants in time, the triangle inequality then gives
  \begin{equation}
    \dt{n}^{1/2} \norm{}{\fu(t_n)}
    \leq
    \norm{\Int}{\tproj \fu} + \norm{\Int}{\tproj \bc{\fu - \fu(t_n)}}
    \leq
    \bc{1 + \dt{n} \abs{\lambda}} \norm{\Int}{\tproj \fu}
    .
  \end{equation}
  Inserting this in \eqref{eqn:mode-growth} concludes the proof, as
  $\operatorname{Re}(\lambda) > 0$.

\end{proof}

By Lemma~\ref{lem:linear}(i) the linearisation is stable for every time step when
$\mathcal{L}_c$ is skew-adjoint in some inner product, since $\fes$ then has a basis
of eigenfunctions whose eigenvalues have zero real part. We consider two cases in
which this holds on every mesh. The first is when $\Dx$ and $\mathcal{A}$ commute,
which by Lemma~\ref{lem:commute} holds for $p = 1$. Then $\mathcal{L}_c$ is
skew-adjoint by the proof of Lemma~\ref{lem:momentum}, so all eigenvalues have zero
real part. The second is \kpone with $c \leq 0$, where by Lemma~\ref{lem:antid}(iv)
\begin{equation}
  \sinner{(\mathcal{S} - 6 c) \su, \su}
  =
  \norm{}{\su_x}^2 + 3 \norm{}{\antid \Dy \su}^2 - 6 c \norm{}{\su}^2
\end{equation}
is positive for non-zero $\su \in \mult^\perp$, as $\su_x = 0$ only on $\mult$.
Thus, $\sinner{(\mathcal{S} - 6 c) \cdot, \cdot}$ is an inner product on
$\mult^\perp$, and $\mathcal{L}_c = \Dx (\mathcal{S} - 6 c)$ is skew-adjoint in it,
since $\Dx$ is skew-adjoint and $\mathcal{S}$ is self-adjoint. This gives the basis of
$\fes$, as $\mathcal{L}_c$ is zero on $\mult$ and maps $\mult^\perp$ to itself by
Lemma~\ref{lem:antid}(iii).

In all other cases $\sinner{(\mathcal{S} - 6 c) \cdot, \cdot}$ need not be an inner
product, and we compute the eigenvalues from the $p \times p$ matrix
\eqref{eqn:Lc-block} for each $\theta$ of the mesh in $x$ and each eigenvalue
$i \mu$ of $\Dy$. If the $p$ eigenvalues of each matrix are distinct and have zero
real part, then the linearisation is stable by Lemma~\ref{lem:linear}(i). If one of
them has non-zero real part, then there is a solution which grows in every time step
by Lemma~\ref{lem:linear}(ii). We will investigate when the linearisation about zero
is stable in \S\ref{sec:numerics:stability}.

Similarly to Lemma~\ref{lem:exist-sd}, Lemma~\ref{lem:structure}
allows us to show that solutions of the space-time scheme exist and, close to
$\fu(t_n)$, are unique for sufficiently small time steps.

\begin{lemma}[Existence and uniqueness of the space-time scheme] \label{lem:exist-fd}

  Let $N_x$ be odd and let $\fu$ solve \eqref{eqn:dis-mixed-system-fd} up
  to $t_n$. Then, for every $R > 0$, there exists
  $\tau^* > 0$, depending on $R$, $\norm{}{\fu(t_n)}$, $q$ and the spatial
  discretisation, such that for $\dt{n} < \tau^*$ the space-time scheme
  \eqref{eqn:dis-mixed-system-fd} has a unique solution
  $\fu \in \bpoly{q}(\Int,\fes)$ with
  $\sup_{t \in \Int} \norm{}{\fu(t) - \fu(t_n)} \leq R$.

\end{lemma}

\begin{proof}

  We begin by eliminating the auxiliary variables. By
  Lemma~\ref{lem:structure}, $\fu$ uniquely determines $\fv$,
  $\fw$ and $\Lambda$, and solutions on $\Int$ are the fixed points of
  $\mathcal{T}(\fu)(t) := \fu(t_n) + \int_{t_n}^t \tproj \Phi(\fu) \di{s}$,
  where we redefine $\Phi(\fu) := - \Dx \fv - 3 \sigma^2 \Dy \fw$. As in the
  proof of Lemma~\ref{lem:exist-sd}, $\Phi$ is a quadratic polynomial in $\fu$.
  Thus, $\Phi$ is bounded and Lipschitz over the set of
  $\fu \in \bpoly{q}(\Int,\fes)$ with
  $\sup_{t \in \Int} \norm{}{\fu(t) - \fu(t_n)} \leq R$. As $\tproj$ is stable
  in $\leb{\infty}(\Int)$ independently of $\dt{n}$, $\mathcal{T}$ is a
  contraction of this set into itself for $\dt{n}$ sufficiently small. We may
  now invoke the Banach fixed point theorem, yielding a unique solution and
  concluding the proof.

\end{proof}

As $\mathcal{L}_c$ is linear, the proof of Lemma~\ref{lem:exist-fd} applies to
the linearisation with no restriction to a neighbourhood of $\fu(t_n)$.

\begin{corollary}[Existence and uniqueness of the linearisation] \label{cor:exist-linear}

  Let $N_x$ be odd and $c \in \real$. Then there exists $\tau^* > 0$,
  depending only on $c$, $q$ and the spatial discretisation, such that if
  $\dt{n} < \tau^*$ for all $n$, the linearisation \eqref{eqn:linear-scheme}
  about $c$ has a unique solution.

\end{corollary}

\begin{proof}

  As in the proof of Lemma~\ref{lem:exist-fd}, solutions on $\Int$ are the
  fixed points of
  $\mathcal{T}(\fu)(t) := \fu(t_n) + \int_{t_n}^t \tproj \mathcal{L}_c \fu \di{s}$.
  Since $\mathcal{L}_c$ is linear, $\mathcal{T}$ is Lipschitz on all of
  $\bpoly{q}(\Int, \fes)$, with constant $C \dt{n} \norm{}{\mathcal{L}_c}$ in
  $\leb{\infty}(\Int)$, where $C$ depends only on $q$ through the stability
  of $\tproj$. Thus, $\mathcal{T}$ is a contraction for
  $\dt{n} < \tau^* := \bc{C \norm{}{\mathcal{L}_c}}^{-1}$, and the Banach
  fixed point theorem gives a unique solution on each $\Int$ in turn.

\end{proof}

\begin{remark}[On the time step restriction] \label{rem:taustar}

  Under the assumption of Lemma~\ref{lem:linear}(i) the linearisation about
  $c$ is uniquely solvable for every time step, so the restriction of
  Corollary~\ref{cor:exist-linear} is not required. We have no such result for
  the nonlinear scheme, but the dependence of $\tau^*$ on the mesh in
  Lemma~\ref{lem:exist-fd} then appears to be an artefact of the argument,
  since it comes mainly from the linear part $\mathcal{L}_0$ of the scheme,
  whose norm grows like $\dx{x}^{-3} + \dx{y}^{-2}$. For $p = 1$,
  $\mathcal{L}_0$ is skew-adjoint, since $\Dx$ and $\mathcal{A}$ commute by
  Lemma~\ref{lem:commute}. In this case, by inverting the linear part of the
  scheme on each time slab, it can be shown that
  $\dt{n} \norm{}{\fu(t_n)} \leq C \, \dx{x}^{3/2} \dx{y}^{1/2}$ suffices for
  the nonlinear scheme, where $C$ depends only on $q$ and $r$.

\end{remark}

As our discretisation is a tensor product in time and space, its temporal
accuracy is that of \cpg{}$(q)$ for systems of ordinary differential
equations. Indeed, for $N_x$ odd, Lemmas~\ref{lem:ham} and
\ref{lem:structure} show that the space-time
scheme is \cpg{}$(q)$ applied to the spatially discrete scheme
\eqref{eqn:ode-sd}, leading to the following result.

\begin{theorem}[Temporal accuracy, \cite{Becher2022}] \label{the:order}

  Let $N_x$ be odd and let the spatial mesh be fixed. Let $\su$ solve
  \eqref{eqn:ode-sd} on $[0,T]$ with
  $\su(0) = \fu(0)$, and let $\fu$ be the solution of
  Lemma~\ref{lem:exist-fd} on each $\Int$, for a fixed $R$. Then, for
  sufficiently small time steps,
  \begin{equation} \label{eqn:order}
    \max_n \norm{}{\fu(t_n) - \su(t_n)} \leq C \tau^{2 q}
    ,
    \qquad
    \sup_{t \in [0,T]} \norm{}{\fu(t) - \su(t)} \leq C \tau^{q+1}
    ,
    \qquad
    \tau := \max_n \dt{n}
    ,
  \end{equation}
  where $C$ depends on $\su$ and on the spatial mesh.

\end{theorem}

We note that the constants in Theorem~\ref{the:order} grow, and the admissible
time steps shrink, with the stiffness of $\Phi$ in \eqref{eqn:ode-sd}, so the estimates are not
uniform in the mesh. The order at the nodes was
shown earlier for this method in
\cite[Theorem~1]{Hairer2010}. As \cite{Becher2022} assumes global
Lipschitz continuity, we apply it to a smooth function of
compact support which is equal to $\Phi$ near $\su([0,T])$. Since for small
time steps the discrete solution of this modified problem remains near
$\su([0,T])$, it coincides with $\fu$ by the uniqueness in
Lemma~\ref{lem:exist-fd}.

\begin{remark}[Alternate forms of the lowest order scheme] \label{rem:lowest}

  Our full discretisation need not be implemented through temporal finite
  elements. For $q = 1$, by Remark~\ref{rem:cpg1}, the scheme reduces
  to the following finite difference discretisation for $\fdu^n := \fu(t_n)$,
  $\fdw^n := \fw(t_n)$ and the constant value $\fdv^{n+1}$ of $\fv$ on
  $\Int$.
  
  Given $\fdu^0 = \interpolant u_0$ and $\fdw^0 = \antid \Dy \fdu^0$, for
  $n = 0, \ldots, N-1$ find $\fdu^{n+1}, \fdv^{n+1}, \fdw^{n+1} \in \fes$
  and $\fdop{\Lambda}^{n+1} \in \mult$ such that
  \begin{equation} \label{eqn:mol}
    \begin{split}
      \sinner{\frac{\fdu^{n+1} - \fdu^n}{\dt{n}}, \phi} + \gx{\fdv^{n+1}, \phi}
      - 3 \sigma^2 \gy{\phi, \nplush{\fdw}}
      &= 0
      \qquad \forall \phi \in \fes
      \\
      \sinner{\fdv^{n+1} - \bc{(\fdu^n)^2 + \fdu^n \fdu^{n+1} + (\fdu^{n+1})^2}, \psi}
      + \ax{\nplush{\fdu}, \psi}
      &= 0
      \qquad \forall \psi \in \fes
      \\
      \gx{\fdw^{n+1}, \chi} - \gy{\fdu^{n+1}, \chi} + \sinner{\fdop{\Lambda}^{n+1}, \chi}
      &= 0
      \qquad \forall \chi \in \fes
      \\
      \sinner{\fdw^{n+1}, \beta}
      &= 0
      \qquad \forall \beta \in \mult
      .
    \end{split}
  \end{equation}
  For $N_x$ odd the last two equations are, by \eqref{eqn:antid-sol},
  $\fdw^{n+1} = \antid \Dy \fdu^{n+1}$ and
  $\fdop{\Lambda}^{n+1} = \Pi_\mult \Dy \fdu^{n+1}$, with $\fdop{\Lambda}^{n+1}$ the
  constant value of $\Lambda$ on $\Int$. By Lemma~\ref{lem:structure} they
  are equivalent to the same equations posed at the midpoint, as the first
  equation conserves $\Pi_\mult \fu$, see the proof of
  Theorem~\ref{the:cons-fd}. This is the \kp counterpart of the
  discretisations used in
  \cite{self:vmkdv,self:defocus}.

  For $p = r = 1$, the coefficients of $\fdu^n$ are its values at the
  nodes, and \eqref{eqn:mol} is also a finite difference scheme in
  space.  This finite difference method can be written explicitly
  by letting $\phi$, $\psi$ and $\chi$ be one at an
  arbitrary node and zero at all other nodes.
\end{remark}

\begin{remark}[A discontinuous scheme] \label{rem:dg}

  For clarity of exposition we have focused on the \emph{continuous}
  finite element space, but this is not necessary. Let $\fesx$ and
  $\fesy$ instead be the discontinuous spaces of the same polynomial
  degrees. We can redefine
  $g_x$ and $g_y$ as the central flux derivatives and $a_x$ as the symmetric
  interior penalty form
  \begin{equation}
    \begin{split}
      \gx{\su, \phi} &:= \sum_{m=0}^{M_x-1} \int_{\Oy} \bc{ \int_{\selement{m}} \su_x \phi \di{x}
                       - \jump{\su}_m \avg{\phi}_m } \di{y},
      \\
      \gy{\su, \phi} &:= \sum_{m=0}^{M_y-1} \int_{\Ox} \bc{ \int_{\selement{m}} \su_y \phi \di{y}
                       - \jump{\su}_m \avg{\phi}_m } \di{x},
      \\
      \ax{\su, \phi} &:= \sum_{m=0}^{M_x-1} \int_{\Oy} \bc{ \int_{\selement{m}} \su_x \phi_x \di{x}
                       - \jump{\su}_m \avg{\phi_x}_m - \jump{\phi}_m \avg{\su_x}_m
                       + \frac{\varsigma}{\dx{x}} \jump{\su}_m \jump{\phi}_m } \di{y}
                       ,
    \end{split}
  \end{equation}
  where $\su_m^-$ and $\su_m^+$ are the left and right limits of $\su$ at
  $x_m$ (or $y_m$ in $g_y$), $\jump{\su}_m := \su_m^- - \su_m^+$ is the jump,
  $\avg{\su}_m := \frac12 \bc{\su_m^- + \su_m^+}$ is the average and
  $\varsigma$ is a sufficiently large penalty parameter. We note that the
  summation ranges for the elements and fluxes are the same since $\Ox$ and $\Oy$ are
  periodic. The space $\fes$ remains a
  tensor product, the discrete derivatives
  skew-symmetric and $a_x$ symmetric, see \cite{self:defocus}. An argument similar to the proof of
  Lemma~\ref{lem:kernel} shows that the antiderivative exists uniquely if
  $N_x = (p + 1) M_x$ is odd. Apart
  from Lemmas~\ref{lem:commute} and~\ref{lem:momentum}, the
  results of
  \S\ref{sec:spatial} and \S\ref{sec:full} for $N_x$ odd then hold as stated. Here
  $N_x$ is odd if and only if $M_x$ is odd and $p$ \emph{even}, so the
  discontinuous scheme allows for even degrees in $x$, unlike the continuous
  scheme. In this work we focus on the continuous case as it requires
  fewer degrees of freedom and is clearer to present. 

\end{remark}

\section{Numerical experiments} \label{sec:numerics}

We will now illustrate the performance of the method proposed
through a series of numerical experiments. Our implementation can be
found in \cite{self:kpcode}, which utilises the Firedrake and PETSc
libraries \cite{Ham2023,Balay2026}, with the temporal discretisation
handled via Irksome \cite{Farrell2021,Andrews2026b}.
All integrals in the scheme are evaluated exactly. The nonlinear system of equations on
each time slab is approximated using Newton's method with an absolute
tolerance of $10^{-12}$ and the direct linear solver MUMPS
\cite{Amestoy2001,Amestoy2019}. We note that in the experiments below
Newton's method converges even for time steps which are large in
comparison to the restriction of Lemma~\ref{lem:exist-fd}. We measure the errors $e_u := u - \fu$ and
$e_w := w - \fw$ against the exact solution in the Bochner norms
\begin{equation} \label{eqn:errors}
  \norm{\ell^\infty(0,T;\leb{2}(\Omega))}{e_u}
  :=
  \max_{1 \leq n \leq N} \norm{\leb{2}(\Omega)}{e_u(t_n)}
  ,
  \qquad
  \norm{\leb{2}(0,T;\leb{2}(\Omega))}{e_u}
  :=
  \bc{\int_0^T \norm{\leb{2}(\Omega)}{e_u}^2 \di{t}}^{1/2}
  ,
\end{equation}
where $\ell^\infty$
denotes the maximum over the nodes $t_n$. Below we abbreviate these
to $\ell^\infty(\leb{2})$ and $\leb{2}(\leb{2})$, and also consider
$\ell^\infty(\sobh{1})$ with the spatial $\sobh{1}$ norm.
To compute the errors, the exact solution is interpolated into a finite element space two degrees
higher on the same mesh, as it cannot always be
expressed using UFL \cite{Alnaes2014}. In the experiments below the mass and energy are
conserved up to the propagation of solver and round-off errors.

\subsection{Convergence} \label{sec:numerics:exact}

We take the two solutions of \S\ref{sec:exact} with $\Omega = [0,10)^2$ and
$T = 1$, where $p$ and $M_x$ are odd, see
Remark~\ref{rem:parity}.

\emph{Genus two solution under \kpone and \kptwo.} We take \eqref{eqn:theta} with
$\vec \kappa = (1, 1) / 10$, $\vec \lambda = (1, -1) / 10$, $H_{11} = 0.85$ and
$H_{22} = 1$. To isolate
each direction we refine one of $\dt{}$, $\dx{x}$, $\dx{y}$, with the other
two fixed such that their errors do not affect the rates. We do this under \kpone,
since under \kptwo the linearisation about zero can be unstable on a fine mesh in
$y$ over a coarse mesh in $x$, see Figure~\ref{fig:meshes}. The errors are given in Appendix~\ref{app:order}, and
Table~\ref{tab:order} summarises the experimental order of convergence (EOC).
In time the rate is $2 q$ at the nodes and $q + 1$ in $\leb{2}(\leb{2})$, as
Theorem~\ref{the:order} predicts. In space the rate in $u$ is $p + 1$ in $x$,
and in $y$ it is $r + 1$ for odd $r$ but only $r$ for even $r$,
as is also observed in
\cite{self:multisym}. In $\ell^\infty(\sobh{1})$ it is one less in both directions.
The rate in $w$ is also $p + 1$ in $x$, but in
$y$ it is $r$ for $r \geq 2$, one less than in $u$ for odd $r \geq 3$. We have
no proof of the spatial rates. Under \kptwo we refine $M_x = M_y$ with $p = r$, and
observe the lower of the two spatial rates.

\begin{figure}[h!]
  \centering
  \caption{\label{fig:cnoidaldev} The oblique cnoidal wave \eqref{eqn:cnoidal}
    under \kptwo over long time,
    $T = 100$. We show the deviation
    $\abs{\mathcal{F}_{i,h}(\fu(t_n)) - \mathcal{F}_{i,h}(\fu(t_0))}$ in the
    discrete mass, momentum and energy, $i = 1, 2, 3$, with $(p,r) = (3,2)$, $M_x = M_y = 9$ and $\dt{} =
0.1$.}
  \includegraphics[width=\textwidth]{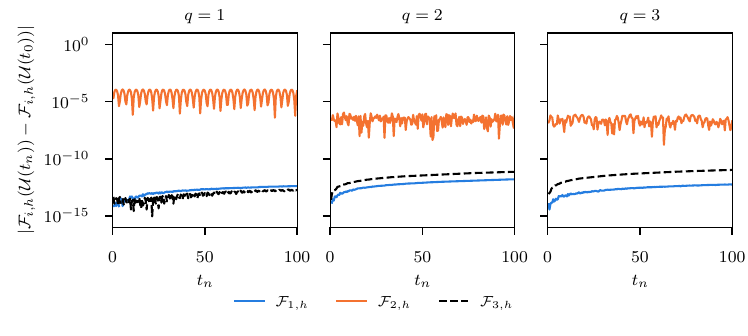}
\end{figure}

\emph{Cnoidal wave under \kpone and \kptwo.} We take \eqref{eqn:cnoidal} with
$a = 0$, $m = 0.9$ and $n_x = n_y = 1$. For $p = r = 3$ we observe similar
convergence under both \kpone and \kptwo, although the EOC oscillates on
the coarser meshes, see Table~\ref{tab:exact}. Over long time,
Figure~\ref{fig:cnoidaldev} shows that the energy and mass of the cnoidal wave
under \kptwo are conserved for each $q$, while the deviation in momentum remains bounded.

\begin{table}[h!]
  \centering
  \small
  \caption{\label{tab:order} The order of the scheme in each direction for the
    exact solutions described in \S\ref{sec:numerics:exact}, given by the EOC between the final two levels of
    Tables~\ref{tab:ordert}, \ref{tab:orderx}, \ref{tab:ordery} and
    \ref{tab:exact}. The degrees are $q$ in $t$, $p$ in $x$ and $r$ in $y$, and
    in the last four columns we refine $M_x = M_y$ with $p = r$.}
  \setlength{\tabcolsep}{4pt}\begin{tabular}{l*{3}{c}@{\hskip 14pt}*{3}{c}@{\hskip 14pt}*{5}{c}@{\hskip 14pt}*{2}{c}@{\hskip 14pt}*{2}{c}}
  \toprule
  Solution & \multicolumn{13}{c@{\hskip 14pt}}{Genus two} & \multicolumn{2}{@{}c}{Cnoidal} \\
  \cmidrule(l{4pt}r{14pt}){2-14} \cmidrule(l{0pt}r{4pt}){15-16}
  Equation & \multicolumn{11}{c@{\hskip 14pt}}{\kpone{}} & \multicolumn{2}{@{}c@{\hskip 14pt}}{\kptwo{}} & \kpone{} & \kptwo{} \\
  \cmidrule(l{4pt}r{14pt}){2-12} \cmidrule(l{0pt}r{14pt}){13-14} \cmidrule(l{0pt}r{4pt}){15-16}
  Direction & \multicolumn{3}{c@{\hskip 14pt}}{$t$} & \multicolumn{3}{@{}c@{\hskip 14pt}}{$x$} & \multicolumn{5}{@{}c@{\hskip 14pt}}{$y$} & \multicolumn{2}{@{}c@{\hskip 14pt}}{$x$ and $y$} & \multicolumn{2}{@{}c}{$x$ and $y$} \\
  \cmidrule(l{4pt}r{14pt}){2-4} \cmidrule(l{0pt}r{14pt}){5-7} \cmidrule(l{0pt}r{14pt}){8-12} \cmidrule(l{0pt}r{14pt}){13-14} \cmidrule(l{0pt}r{4pt}){15-16}
  Degree & 1 & 2 & 3 & 1 & 3 & 5 & 1 & 2 & 3 & 4 & 5 & 1 & 3 & 3 & 3 \\
  \midrule
   & \multicolumn{15}{c}{$\ell^\infty(\leb{2})$} \\
  \cmidrule(l{4pt}r{4pt}){2-16}
  EOC in $u$ & 2.00 & 4.00 & 5.97 & 1.99 & 4.01 & 6.01 & 2.00 & 2.10 & 4.16 & 3.93 & 6.26 & 2.00 & 4.09 & 4.05 & 4.21 \\
  EOC in $w$ & 2.00 & 4.00 & 5.93 & 1.99 & 4.07 & 6.26 & 2.00 & 1.95 & 3.09 & 3.95 & 5.14 & 2.00 & 3.09 & 3.10 & 3.16 \\
  \midrule
   & \multicolumn{3}{c@{\hskip 14pt}}{$\leb{2}(\leb{2})$} & \multicolumn{12}{@{}c}{$\ell^\infty(\sobh{1})$} \\
  \cmidrule(l{4pt}r{14pt}){2-4} \cmidrule(l{0pt}r{4pt}){5-16}
  EOC in $u$ & 2.00 & 3.00 & 4.01 & 1.03 & 3.00 & 4.98 & 1.01 & 1.10 & 3.10 & 2.92 & 5.01 & 1.01 & 3.07 & 3.05 & 3.19 \\
  \bottomrule
\end{tabular}

\end{table}




\subsection{Transverse instability of the line soliton} \label{sec:numerics:stability}

Under \kpone the line soliton $2 k^2 \operatorname{sech}^2\bc{k \xi}$,
$\xi := x - 4 k^2 t$, is unstable to transverse perturbations $e^{i \ell y}$
with $0 < \ell < k^2$ \cite{Rousset2009}, and under \kptwo it is
stable \cite{Mizumachi2012}. In \cite{Rousset2009}, the growth rate is
shown to be
\begin{equation} \label{eqn:gamma}
  \gamma(\ell) = 4 \ell \sqrt{k^2 - \ell}
  ,
\end{equation}
with our normalisation, and the growing mode is also known explicitly. With $b
:= \sqrt{k^2 - \ell}$ it is $f(\xi) e^{i \ell y + \gamma(\ell) t}$, where
$f := \partial_\xi^2 \bc{e^{b \xi} \operatorname{sech}(k \xi)}$.

\begin{figure}[t!]
  \centering
  \caption{\label{fig:transverse} (a) The ratio $\norm{}{\partial_y \fu} /
    \norm{}{\partial_y \fu(0)}$ over $0 \leq t_n \leq 20$ for the line soliton
    \eqref{eqn:seeded} under \kpone (solid) and \kptwo (dotted), with
    $\dt{} = 0.05$, against $e^{\gamma(\ell) t}$ (circles). (b) The
    growth of $\norm{}{\fw}$ from round-off in runs of the nonlinear scheme
    under \kptwo for the line soliton without the perturbation, with
    $(p,r) = (3,2)$, $M_x = 41$ and $M_y = 48$ or $32$, where the
    linearisation about zero is unstable and stable respectively, and with
    $(p,r) = (1,2)$, $M_x = 123$, $M_y = 48$.}
  \includegraphics[width=\textwidth]{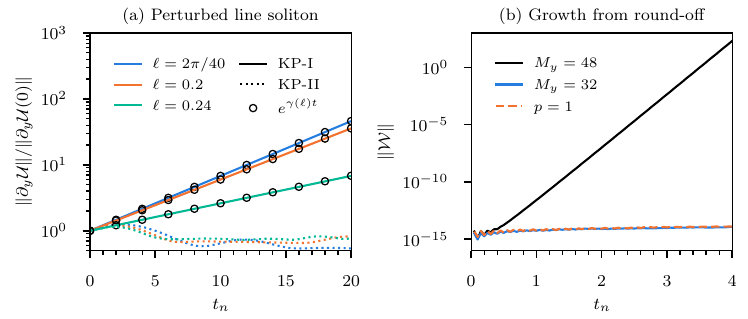}
\end{figure}

Under both \kpone and \kptwo we take $k = 0.5$ and $\ell = 2 \pi / 40$, $0.2$ and $0.24$ on
$[0, 80) \times [0, 2\pi/\ell)$ with $(p,r) = (5,3)$,
$M_x = 51$, $M_y = 6$ and $q = 1$. The initial condition is
\begin{equation} \label{eqn:seeded}
  u_0
  =
  \sum_{j \in \mathbb{Z}} \bs{
    2 k^2 \operatorname{sech}^2\bc{k \xi_j}
    + 10^{-5} \frac{f(\xi_j)}{\max \abs{f}} \, \cos{\ell y}
  }
  ,
  \qquad
  \xi_j := x - 15 - 80 j
  .
\end{equation}
Figure~\ref{fig:transverse}(a) shows that under \kpone the perturbation grows
as $e^{\gamma(\ell) t}$, and that under \kptwo the same perturbation does not
grow significantly. Thus, the growth under \kpone is that of the equation, and
the scheme reproduces its rate.

Under \kptwo growth can come from the scheme, see
Figure~\ref{fig:transverse}(b). We run \cpg{}$(1)$ on $[0,40)^2$ with
$\dt{} = 0.05$, where the initial condition is the line soliton
$u_0 = 2 k^2 \operatorname{sech}^2\bc{k (x - 20)}$ with $k = 0.5$, without the
perturbation. The exact solution remains independent of $y$, with $w = 0$. On
the mesh $M_x = 41$, $M_y = 48$ with $(p,r) = (3,2)$, $\norm{}{\fw}$ grows
from round-off, while the energy is conserved. This growth depends on the mesh
in $y$, and it is avoided on the mesh $M_y = 32$, where $\norm{}{\fw}$ remains
at round-off. It is also avoided with $p = 1$, for which $\Dx$ and
$\mathcal{A}$ commute.

To understand this growth we consider the linearisation about zero, see
Definition~\ref{def:linear}. By Lemma~\ref{lem:linear} with $c = 0$ it is
unstable if $\mathcal{L}_0$ has an eigenvalue with non-zero real part. The
eigenvalues depend on the spatial mesh and on the degrees $p$ and $r$, but not
on the time step, so we cannot avoid this growth by taking smaller time steps.
Under \kpone, or when $\Dx$ and $\mathcal{A}$ commute, the linearisation is
stable on every mesh, see \S\ref{sec:full}.

\begin{figure}[h!]
  \centering
  \caption{\label{fig:meshes} The stability of the linearisation under \kptwo
    for odd $M_x$, with the degrees $(p,r)$ and domains of each experiment. The
    linearisation about zero, Definition~\ref{def:linear}, is unstable where
    $\mathcal{L}_0$ has an eigenvalue with non-zero real part. For $(5,3)$ in \S\ref{sec:numerics:stability} we
    mark it as unstable if this is the case for one of the three $\ell$. For
    $p = 1$ it is stable for every $r$. Circles mark the meshes with $p > 1$ used in our
    numerical experiments under \kptwo, with those of Appendix~\ref{app:order}
    under \S\ref{sec:numerics:exact}.}
  \includegraphics[width=\textwidth]{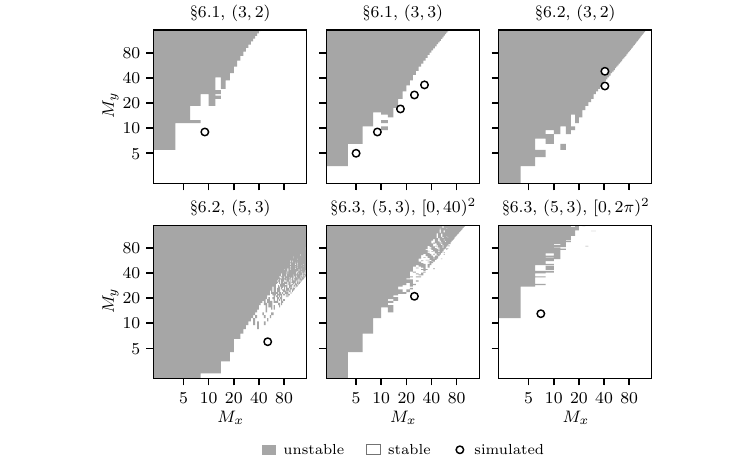}
\end{figure}

Figure~\ref{fig:meshes} shows where the linearisation is unstable
under \kptwo, for the degrees and domains of each experiment. For
fixed degrees and $M_y$ it is stable when $M_x$ is sufficiently
large. Thus, the growth can be avoided by refining in $x$. On the
meshes of our experiments, marked by circles, it is unstable only for
$(M_x,M_y) = (41, 48)$ above. We check the figure against runs of the
nonlinear scheme from $u_0 = 10^{-3} \cos{2 \pi x / L_x}$, on both
sides of the edge of the unstable region for some $M_x$ in each
panel. In each run $\norm{}{\fw}$ grows from round-off exactly when
the linearisation is unstable.

\FloatBarrier

\subsection{Dynamics of two-dimensional solutions} \label{sec:numerics:dynamics}

Finally, we examine the lowest order member of the scheme, $q = 1$, i.e.,
\eqref{eqn:mol}, on solutions which are not
travelling waves, with an absolute Newton tolerance of $10^{-10}$. Since
$\fw = \antid \Dy \fu$ is zero when $\fu$ is independent of $y$, we use
$\norm{}{\fw}$ as a proxy for the magnitude of the transverse part of the solution at each
time level. The norms of the other components are not shown, since
$\frac12 \norm{}{\fu}^2$ is the momentum and is nearly conserved, and $\fv$
is not zero when $\fu$ is independent of $y$.

\emph{Bent line soliton.} Under both \kpone and \kptwo
we take a line soliton with a bent crest on $\Omega = [0,40)^2$,
\begin{equation} \label{eqn:bent}
  u_0
  =
  2 k^2 \operatorname{sech}^2\bc{k (x - 20) + \epsilon \cos{2 \pi y / 40}},
  \qquad
  k = 0.5,
  \quad
  \epsilon = 0.3
  ,
\end{equation}
with the phase folded into one period in $x$, and $T = 40$. By
\eqref{eqn:gamma}, under \kpone only $\ell = 2 \pi / 40$ is unstable on this
box, and under \kptwo the soliton is stable \cite{Mizumachi2012}.

\begin{figure}[h!]
  \centering
  \caption{\label{fig:lump} The bent line soliton \eqref{eqn:bent} with
    $(p,r) = (5,3)$, $M_x = 25$, $M_y = 21$, $q = 1$ and
    $\dt{} = 0.1$. We show $\fu$, and $\norm{}{\fw}$ against $t_n$ under \kpone
    and \kptwo. The circles mark the times of the snapshots.}
  \includegraphics[width=\textwidth]{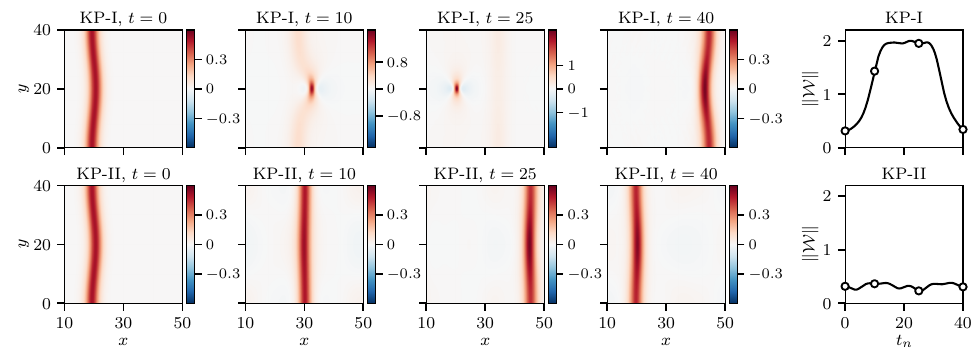}
\end{figure}

Figure~\ref{fig:lump} shows the solution on the shifted domain
$[10,50) \times [0,40)$. Under \kpone the crest breaks into a
lump, and returns to a bent line soliton by the end time. This is not an artefact of the scheme, since
the breakup and the
return are close to the exact solutions of \kpone in which a line soliton emits
or absorbs a chain of lumps \cite{Stepanyants2022}.
Under \kptwo the crest remains a line.

\begin{figure}[h!]
  \centering
  \caption{\label{fig:trig} The data \eqref{eqn:trig} under \kpone with
    $(p,r) = (5,3)$, $M_x = 25$, $M_y = 22$, $q = 1$ and $\dt{} = 0.05$. We
    show $\fu$, and $\norm{}{\fw}$ against $t_n$. The circles mark the times
    of the snapshots.}
  \includegraphics[width=\textwidth]{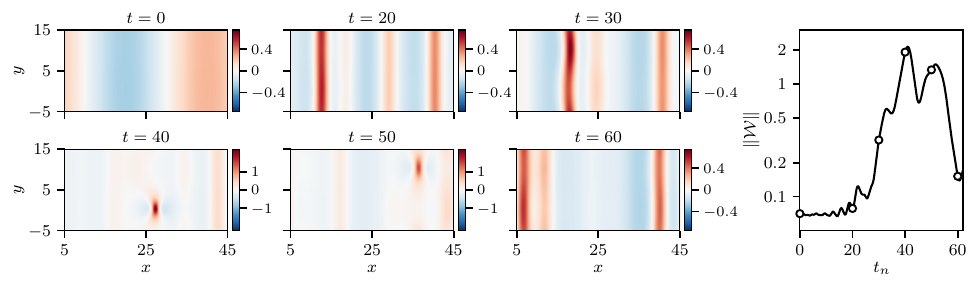}
\end{figure}

\emph{Trigonometric waves.} Under KdV a cosine breaks up into a train of
solitons \cite{Zabusky1965}. Under \kpone we consider
\begin{equation} \label{eqn:trig}
  u_0 = \frac14 \cos{2 \pi x / 40} \bc{1 + 10^{-2} \cos{2 \pi y / 20}}
\end{equation}
on $[0,40) \times [0,20)$, which we translate by $\dx{y}/2$ in $y$ such that
the lumps form inside an element. Figure~\ref{fig:trig} shows the solution on
the shifted domain $[5,45) \times [-5,15)$. The cosine first breaks up into line solitons, as
under KdV. By \eqref{eqn:gamma} the tallest is only unstable to
$\ell = 2 \pi / 20$ on this box, and the
crest pinches off a lump. The lump is reabsorbed and
re-emerges half a box away in $y$, and later the crests are nearly
straight again, with $\norm{}{\fw}$ at a local minimum.

\begin{figure}[h!]
  \centering
  \caption{\label{fig:resonant} The data \eqref{eqn:resonant} under \kpone and
    \kptwo with $(p,r) = (5,3)$, $M_x = 7$, $M_y = 13$, $q = 1$ and
    $\dt{} = 0.005$. We show $\fu$, and $\norm{}{\fw}$ against $t_n$. The
    circles mark the times of the snapshots.}
  \includegraphics[width=\textwidth]{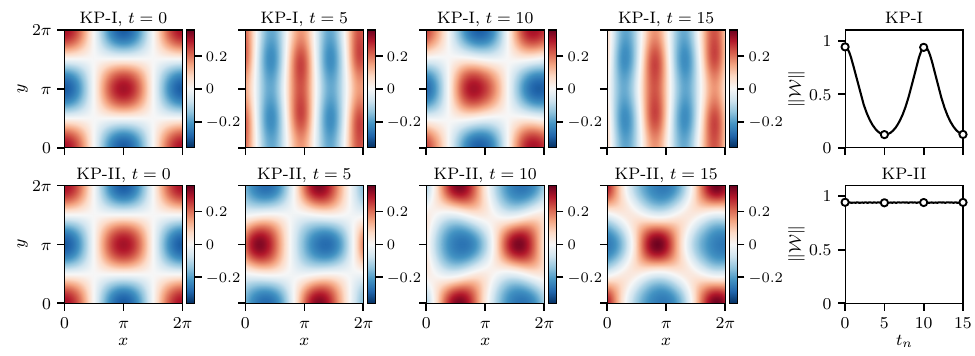}
\end{figure}

\emph{Resonant waves.} Under both \kpone and \kptwo we take
\begin{equation} \label{eqn:resonant}
  u_0
  =
  \frac{3}{10} \cos{x} \cos{y}
  =
  \frac{3}{20} \bs{\cos{x + y} + \cos{x - y}}
\end{equation}
on $[0, 2 \pi)^2$. Under \kpone the linearisation of \eqref{eqn:kp}
about zero is solved by $\cos{x \pm y + 4 t}$, and also by
$\cos{2 x + 8 t}$, whose phase is the sum of theirs. Thus, the two
waves in \eqref{eqn:resonant} are in resonance with a wave independent
of $y$. Under \kptwo there is no such
resonance. Figure~\ref{fig:resonant} shows that under \kpone the
solution has a reduced dependence on $y$ at $t = 5$ and $15$, with
$\norm{}{\fw}$ reducing significantly. Under \kptwo the solution
remains two-dimensional in space, and $\norm{}{\fw}$ is almost constant.

\FloatBarrier

\section{Conclusion}\label{sec:conclusion}

In this paper we have constructed a space-time finite element
discretisation of \kp with a consistent Hamiltonian structure. In
particular, our discretisation conserves a discrete mass and
Hamiltonian. We built this discretisation through tensor products of
one-dimensional finite element methods. We found that this method
converges independently in time and both spatial dimensions under the
restriction that the number of degrees of freedom in $x$-space must be
odd. In practice, this restriction requires both an odd number of
elements and an odd spatial degree in the $x$-direction.

We further found that the linearisation of our discretisation about
zero is unconditionally stable when the solution itself is unstable,
i.e., for \kpone. Conversely, for \kptwo, where the solution is
stable, the linearisation is only conditionally stable, although the
Hamiltonian is conserved. In practice this imposes, unless $p = 1$,
that the $y$-direction of the discretisation cannot be too well
resolved relative to the $x$-direction. Through designing a momentum
conserving discretisation, one immediately obtains $\leb{2}(\Omega)$
stability over time. We conjecture that, by generalising the
methodology outlined in \cite{Bona2013} to \kp
following the ideas outlined in this paper, such a discretisation
could be designed. We leave the design of such a method as future
work.

\FloatBarrier

\printbibliography

\appendix
\section{Convergence tables for \S\ref{sec:numerics:exact}} \label{app:order}

Here we give the errors from which Table~\ref{tab:order} is computed. In Tables~\ref{tab:ordert}, \ref{tab:orderx} and \ref{tab:ordery} we refine
$\dt{}$, $\dx{x}$ and $\dx{y}$ respectively, with the other two fixed, for the
genus two solution of \S\ref{sec:numerics:exact} under \kpone. Table~\ref{tab:ordert} confirms both
rates of \eqref{eqn:order}. At the nodes we observe rate $2 q$, the
superconvergence of \cpg{}$(q)$ \cite{Hulme1972a},
and in $\leb{2}(\leb{2})$ rate $q + 1$, the order of approximation by
polynomials of degree $q$ in time. The two coincide only for $q = 1$.

\begin{table}[h!]
  \centering
  \small
  \caption{\label{tab:ordert} The order in $t$ for the genus two solution under
    \kpone, with $p = r = 9$,
    $M_x = M_y = 9$ and $\dt{} = 1 / N$. The integral in \eqref{eqn:errors} is
    evaluated with five Gauss points on each time slab.}
  \begin{tabular}{cccccccccc}
  \toprule
  $q$ & $N$ & $\norm{\ell^\infty(\leb{2})}{e_u}$ & EOC & $\norm{\leb{2}(\leb{2})}{e_u}$ & EOC & $\norm{\ell^\infty(\leb{2})}{e_w}$ & EOC & $\norm{\leb{2}(\leb{2})}{e_w}$ & EOC \\
  \midrule
  1 & 16 & $4.52 \times 10^{-3}$ & -- & $3.13 \times 10^{-3}$ & -- & $4.28 \times 10^{-3}$ & -- & $2.89 \times 10^{-3}$ & -- \\
   & 32 & $1.13 \times 10^{-3}$ & 1.99 & $7.88 \times 10^{-4}$ & 1.99 & $1.07 \times 10^{-3}$ & 2.00 & $7.26 \times 10^{-4}$ & 1.99 \\
   & 64 & $2.84 \times 10^{-4}$ & 2.00 & $1.97 \times 10^{-4}$ & 2.00 & $2.69 \times 10^{-4}$ & 2.00 & $1.82 \times 10^{-4}$ & 2.00 \\
   & 128 & $7.10 \times 10^{-5}$ & 2.00 & $4.94 \times 10^{-5}$ & 2.00 & $6.72 \times 10^{-5}$ & 2.00 & $4.54 \times 10^{-5}$ & 2.00 \\
  \midrule
  2 & 4 & $1.58 \times 10^{-3}$ & -- & $1.60 \times 10^{-3}$ & -- & $1.36 \times 10^{-3}$ & -- & $1.37 \times 10^{-3}$ & -- \\
   & 8 & $1.11 \times 10^{-4}$ & 3.84 & $1.79 \times 10^{-4}$ & 3.16 & $9.20 \times 10^{-5}$ & 3.88 & $1.54 \times 10^{-4}$ & 3.16 \\
   & 16 & $7.14 \times 10^{-6}$ & 3.95 & $2.14 \times 10^{-5}$ & 3.07 & $5.90 \times 10^{-6}$ & 3.96 & $1.84 \times 10^{-5}$ & 3.06 \\
   & 32 & $4.49 \times 10^{-7}$ & 3.99 & $2.64 \times 10^{-6}$ & 3.02 & $3.71 \times 10^{-7}$ & 3.99 & $2.27 \times 10^{-6}$ & 3.02 \\
   & 64 & $2.82 \times 10^{-8}$ & 4.00 & $3.29 \times 10^{-7}$ & 3.00 & $2.32 \times 10^{-8}$ & 4.00 & $2.83 \times 10^{-7}$ & 3.00 \\
  \midrule
  3 & 1 & $2.59 \times 10^{-2}$ & -- & $2.04 \times 10^{-2}$ & -- & $2.36 \times 10^{-2}$ & -- & $1.74 \times 10^{-2}$ & -- \\
   & 2 & $1.38 \times 10^{-3}$ & 4.23 & $1.47 \times 10^{-3}$ & 3.79 & $1.07 \times 10^{-3}$ & 4.46 & $1.16 \times 10^{-3}$ & 3.91 \\
   & 4 & $3.43 \times 10^{-5}$ & 5.33 & $8.28 \times 10^{-5}$ & 4.15 & $2.37 \times 10^{-5}$ & 5.50 & $6.46 \times 10^{-5}$ & 4.16 \\
   & 8 & $6.88 \times 10^{-7}$ & 5.64 & $4.97 \times 10^{-6}$ & 4.06 & $4.78 \times 10^{-7}$ & 5.63 & $3.87 \times 10^{-6}$ & 4.06 \\
   & 16 & $1.10 \times 10^{-8}$ & 5.97 & $3.08 \times 10^{-7}$ & 4.01 & $7.85 \times 10^{-9}$ & 5.93 & $2.39 \times 10^{-7}$ & 4.02 \\
  \bottomrule
\end{tabular}

\end{table}

\begin{table}[h!]
  \centering
  \small
  \caption{\label{tab:orderx} The order in $x$ for the genus two solution under
    \kpone, with $r = 9$,
    $M_y = 9$, $q = 3$ and $\dt{} = 1 / 32$.}
  \begin{tabular}{cccccccc}
  \toprule
  $p$ & $M_x$ & $\norm{\ell^\infty(\leb{2})}{e_u}$ & EOC & $\norm{\ell^\infty(\sobh{1})}{e_u}$ & EOC & $\norm{\ell^\infty(\leb{2})}{e_w}$ & EOC \\
  \midrule
  1 & 9 & $6.30 \times 10^{-2}$ & -- & $1.69 \times 10^{-1}$ & -- & $5.78 \times 10^{-2}$ & -- \\
   & 17 & $1.89 \times 10^{-2}$ & 1.90 & $7.91 \times 10^{-2}$ & 1.20 & $1.65 \times 10^{-2}$ & 1.97 \\
   & 33 & $5.12 \times 10^{-3}$ & 1.97 & $3.86 \times 10^{-2}$ & 1.08 & $4.43 \times 10^{-3}$ & 1.98 \\
   & 65 & $1.33 \times 10^{-3}$ & 1.99 & $1.92 \times 10^{-2}$ & 1.03 & $1.15 \times 10^{-3}$ & 1.99 \\
  \midrule
  3 & 5 & $3.90 \times 10^{-3}$ & -- & $1.33 \times 10^{-2}$ & -- & $3.45 \times 10^{-3}$ & -- \\
   & 9 & $2.37 \times 10^{-4}$ & 4.76 & $1.96 \times 10^{-3}$ & 3.26 & $1.69 \times 10^{-4}$ & 5.13 \\
   & 17 & $1.85 \times 10^{-5}$ & 4.01 & $2.94 \times 10^{-4}$ & 2.99 & $9.11 \times 10^{-6}$ & 4.60 \\
   & 33 & $1.30 \times 10^{-6}$ & 4.01 & $4.03 \times 10^{-5}$ & 3.00 & $6.12 \times 10^{-7}$ & 4.07 \\
  \midrule
  5 & 5 & $4.71 \times 10^{-5}$ & -- & $3.44 \times 10^{-4}$ & -- & $6.33 \times 10^{-5}$ & -- \\
   & 9 & $1.41 \times 10^{-6}$ & 5.97 & $1.92 \times 10^{-5}$ & 4.91 & $1.84 \times 10^{-6}$ & 6.02 \\
   & 13 & $1.59 \times 10^{-7}$ & 5.93 & $3.10 \times 10^{-6}$ & 4.96 & $9.81 \times 10^{-8}$ & 7.97 \\
   & 17 & $3.16 \times 10^{-8}$ & 6.01 & $8.16 \times 10^{-7}$ & 4.98 & $1.61 \times 10^{-8}$ & 6.73 \\
   & 21 & $8.89 \times 10^{-9}$ & 6.01 & $2.85 \times 10^{-7}$ & 4.98 & $4.29 \times 10^{-9}$ & 6.26 \\
  \bottomrule
\end{tabular}

\end{table}

\begin{table}[h!]
  \centering
  \small
  \caption{\label{tab:ordery} The order in $y$ for the genus two solution under
    \kpone, with $p = 9$,
    $M_x = 9$, $q = 3$ and $\dt{} = 1 / 32$.}
  \begin{tabular}{cccccccc}
  \toprule
  $r$ & $M_y$ & $\norm{\ell^\infty(\leb{2})}{e_u}$ & EOC & $\norm{\ell^\infty(\sobh{1})}{e_u}$ & EOC & $\norm{\ell^\infty(\leb{2})}{e_w}$ & EOC \\
  \midrule
  1 & 9 & $5.18 \times 10^{-2}$ & -- & $1.54 \times 10^{-1}$ & -- & $5.06 \times 10^{-2}$ & -- \\
   & 17 & $1.29 \times 10^{-2}$ & 2.18 & $7.09 \times 10^{-2}$ & 1.22 & $1.29 \times 10^{-2}$ & 2.15 \\
   & 33 & $3.40 \times 10^{-3}$ & 2.01 & $3.58 \times 10^{-2}$ & 1.03 & $3.41 \times 10^{-3}$ & 2.01 \\
   & 65 & $8.77 \times 10^{-4}$ & 2.00 & $1.81 \times 10^{-2}$ & 1.01 & $8.78 \times 10^{-4}$ & 2.00 \\
  \midrule
  2 & 9 & $6.33 \times 10^{-3}$ & -- & $4.56 \times 10^{-2}$ & -- & $1.64 \times 10^{-2}$ & -- \\
   & 17 & $1.76 \times 10^{-3}$ & 2.02 & $2.34 \times 10^{-2}$ & 1.05 & $4.90 \times 10^{-3}$ & 1.89 \\
   & 33 & $4.57 \times 10^{-4}$ & 2.03 & $1.17 \times 10^{-2}$ & 1.04 & $1.34 \times 10^{-3}$ & 1.95 \\
   & 65 & $1.10 \times 10^{-4}$ & 2.10 & $5.54 \times 10^{-3}$ & 1.10 & $3.57 \times 10^{-4}$ & 1.95 \\
  \midrule
  3 & 5 & $1.15 \times 10^{-2}$ & -- & $7.65 \times 10^{-2}$ & -- & $1.48 \times 10^{-2}$ & -- \\
   & 9 & $3.45 \times 10^{-4}$ & 5.96 & $4.20 \times 10^{-3}$ & 4.94 & $1.06 \times 10^{-3}$ & 4.48 \\
   & 17 & $1.65 \times 10^{-5}$ & 4.78 & $3.85 \times 10^{-4}$ & 3.75 & $1.26 \times 10^{-4}$ & 3.36 \\
   & 33 & $1.05 \times 10^{-6}$ & 4.16 & $4.92 \times 10^{-5}$ & 3.10 & $1.62 \times 10^{-5}$ & 3.09 \\
  \midrule
  4 & 5 & $3.05 \times 10^{-4}$ & -- & $3.03 \times 10^{-3}$ & -- & $7.65 \times 10^{-4}$ & -- \\
   & 9 & $2.14 \times 10^{-5}$ & 4.52 & $3.87 \times 10^{-4}$ & 3.50 & $8.69 \times 10^{-5}$ & 3.70 \\
   & 17 & $1.53 \times 10^{-6}$ & 4.15 & $4.83 \times 10^{-5}$ & 3.28 & $7.87 \times 10^{-6}$ & 3.78 \\
   & 33 & $1.13 \times 10^{-7}$ & 3.93 & $6.96 \times 10^{-6}$ & 2.92 & $5.75 \times 10^{-7}$ & 3.95 \\
  \midrule
  5 & 5 & $1.17 \times 10^{-4}$ & -- & $1.50 \times 10^{-3}$ & -- & $2.08 \times 10^{-4}$ & -- \\
   & 9 & $3.22 \times 10^{-6}$ & 6.11 & $7.50 \times 10^{-5}$ & 5.09 & $7.82 \times 10^{-6}$ & 5.59 \\
   & 13 & $1.59 \times 10^{-7}$ & 8.19 & $5.43 \times 10^{-6}$ & 7.14 & $1.05 \times 10^{-6}$ & 5.47 \\
   & 17 & $2.58 \times 10^{-8}$ & 6.78 & $1.18 \times 10^{-6}$ & 5.69 & $2.56 \times 10^{-7}$ & 5.25 \\
   & 21 & $6.86 \times 10^{-9}$ & 6.26 & $4.10 \times 10^{-7}$ & 5.01 & $8.64 \times 10^{-8}$ & 5.14 \\
  \bottomrule
\end{tabular}

\end{table}

For the last four columns of Table~\ref{tab:order} we refine $M_x = M_y$, see
Table~\ref{tab:exact}. For the
cnoidal wave the coarser meshes are pre-asymptotic, so we add the mesh
$M_x = 25$.

\begin{table}[h!]
  \centering
  \small
  \caption{\label{tab:exact} The order in $x$ and $y$ for the genus two solution under \kptwo and
    the oblique
    cnoidal wave under \kpone and \kptwo, with
    $M_x = M_y$ and $q = 3$. Here $\dt{} = 1 / 32$ for the genus two solution
    and $0.02$ for the cnoidal wave, such that the temporal error does not affect
    the rates.}
  \begin{tabular}{llccccccc}
  \toprule
  Solution & $(p,r)$ & $M_x$ & $\norm{\ell^\infty(\leb{2})}{e_u}$ & EOC & $\norm{\ell^\infty(\sobh{1})}{e_u}$ & EOC & $\norm{\ell^\infty(\leb{2})}{e_w}$ & EOC \\
  \midrule
  Genus two, \kptwo{} & $(1,1)$ & 9 & $8.88 \times 10^{-2}$ & -- & $2.13 \times 10^{-1}$ & -- & $8.85 \times 10^{-2}$ & -- \\
   &  & 17 & $2.56 \times 10^{-2}$ & 1.96 & $1.03 \times 10^{-1}$ & 1.15 & $2.55 \times 10^{-2}$ & 1.96 \\
   &  & 33 & $6.84 \times 10^{-3}$ & 1.99 & $5.12 \times 10^{-2}$ & 1.05 & $6.81 \times 10^{-3}$ & 1.99 \\
   &  & 65 & $1.77 \times 10^{-3}$ & 2.00 & $2.58 \times 10^{-2}$ & 1.01 & $1.76 \times 10^{-3}$ & 2.00 \\
  \midrule
  Genus two, \kptwo{} & $(3,3)$ & 5 & $1.90 \times 10^{-2}$ & -- & $1.24 \times 10^{-1}$ & -- & $2.68 \times 10^{-2}$ & -- \\
   &  & 9 & $4.34 \times 10^{-4}$ & 6.43 & $4.90 \times 10^{-3}$ & 5.49 & $1.16 \times 10^{-3}$ & 5.34 \\
   &  & 17 & $2.26 \times 10^{-5}$ & 4.65 & $4.55 \times 10^{-4}$ & 3.74 & $1.26 \times 10^{-4}$ & 3.49 \\
   &  & 33 & $1.49 \times 10^{-6}$ & 4.09 & $5.95 \times 10^{-5}$ & 3.07 & $1.63 \times 10^{-5}$ & 3.09 \\
  \midrule
  Cnoidal, \kpone{} & $(3,3)$ & 5 & $4.38 \times 10^{-2}$ & -- & $2.89 \times 10^{-1}$ & -- & $5.69 \times 10^{-2}$ & -- \\
   &  & 9 & $3.18 \times 10^{-3}$ & 4.46 & $3.79 \times 10^{-2}$ & 3.46 & $4.92 \times 10^{-3}$ & 4.17 \\
   &  & 17 & $1.17 \times 10^{-4}$ & 5.19 & $2.50 \times 10^{-3}$ & 4.28 & $4.83 \times 10^{-4}$ & 3.65 \\
   &  & 25 & $2.26 \times 10^{-5}$ & 4.28 & $6.93 \times 10^{-4}$ & 3.32 & $1.39 \times 10^{-4}$ & 3.23 \\
   &  & 33 & $7.33 \times 10^{-6}$ & 4.05 & $2.97 \times 10^{-4}$ & 3.05 & $5.88 \times 10^{-5}$ & 3.10 \\
  \midrule
  Cnoidal, \kptwo{} & $(3,3)$ & 5 & $7.55 \times 10^{-2}$ & -- & $4.89 \times 10^{-1}$ & -- & $1.07 \times 10^{-1}$ & -- \\
   &  & 9 & $2.82 \times 10^{-3}$ & 5.59 & $3.19 \times 10^{-2}$ & 4.64 & $6.12 \times 10^{-3}$ & 4.87 \\
   &  & 17 & $2.45 \times 10^{-4}$ & 3.84 & $5.14 \times 10^{-3}$ & 2.87 & $7.14 \times 10^{-4}$ & 3.38 \\
   &  & 25 & $2.38 \times 10^{-5}$ & 6.05 & $7.19 \times 10^{-4}$ & 5.10 & $1.42 \times 10^{-4}$ & 4.19 \\
   &  & 33 & $7.39 \times 10^{-6}$ & 4.21 & $2.97 \times 10^{-4}$ & 3.19 & $5.89 \times 10^{-5}$ & 3.16 \\
  \bottomrule
\end{tabular}

\end{table}

\end{document}